\documentclass[11pt,reqno,twoside]{amsart}

\usepackage[T1]{fontenc}
\usepackage{mathtools,amssymb,amsthm,mathrsfs,xcolor}
\usepackage{graphicx}
\usepackage{enumitem}
\usepackage[section]{placeins} 
\usepackage[colorlinks=true]{hyperref}
\hypersetup{
	citecolor=blue,
	linkcolor=blue,
}

\numberwithin{equation}{section}
\graphicspath{{../Figuras/}}

\theoremstyle{plain}
\newtheorem{theorem}{Theorem} 

\newtheorem{lemma}{Lemma}[section]
\newtheorem{proposition}[lemma]{Proposition}
\newtheorem{corollary}[lemma]{Corollary}

\theoremstyle{definition}
\newtheorem{definition}[lemma]{Definition}

\theoremstyle{remark}
\newtheorem{remark}[lemma]{Remark}

\newif\ifdraft
\drafttrue
\draftfalse

\ifdraft
	\usepackage{setspace}
	\usepackage[margin=3cm]{geometry}
\else
	\mathtoolsset{showonlyrefs}
	\usepackage[margin=3cm]{geometry}
\fi

\newcommand{\R}{\mathbb{R}}

\newcommand{\eps}{\varepsilon}
\newcommand{\dvol}{\,\mathrm{d}\mathrm{vol}}
\newcommand{\dive}{\mathrm{div}}
\DeclareMathOperator{\ind}{ind}
\DeclareMathOperator{\sgn}{sgn}
\DeclareMathOperator{\tr}{tr}
\DeclareMathOperator{\osc}{osc}

\title[Global bifurcation for the Allen--Cahn equation]
{Global bifurcation and reconnection of branches
for the Allen--Cahn equation on closed manifolds}

\author[J. H. Andrade]{Jo\~ao Henrique Andrade}
\address{\!\!\!\begin{tabular}{l}
Institute of Mathematics and Statistics \\
University of S\~ao Paulo \\
05508-090, S\~ao Paulo-SP, Brazil
\end{tabular}
}
\email{andradejh@ime.usp.br}

\author[D. Corona]{Dario Corona}
\address{\!\!\!\begin{tabular}{l}
School of Science and Technology \\
University of Camerino \\
Via Madonna delle Carceri 9\\
Camerino, 62032, Italy
\end{tabular}
}
\email{dario.corona@unicam.it}

\author[P. Piccione]{Paolo Piccione}
\address{\!\!\!\begin{tabular}{{p{5.5cm}l}}
Department of Mathematics  & Institute of Mathematics and Statistics \\
School of Sciences  & University of S\~ao Paulo \\
Great Bay University  & 05508-090, S\~ao Paulo-SP, Brazil \\
523000, Dongguan-GD, China  & (permanent address)
\end{tabular}
}
\email{paolo.piccione@gbu.edu.cn, paolo.piccione@usp.br}

\author[S. Yuan]{Shenglan Yuan*}
\address{\!\!\!\begin{tabular}{l}
Department of Mathematics \\
School of Sciences \\
Great Bay University \\
523000, Dongguan-GD, China
\end{tabular}
}
\email{shenglan.yuan@gbu.edu.cn}


\date{}

\begin{document}

\begin{abstract}
	We study the branches of nonconstant solutions
	of the Allen--Cahn equation $-\eps^2\Delta_g u + u^3 - u = 0$
	on a closed Riemannian manifold,
	using $\eps$ as bifurcation parameter.
	When the eigenvalues of the Laplacian are simple,
	a branch bifurcates from the trivial solution $u \equiv 0$
	at each value $\eps_k = \lambda_k^{-1/2}$;
	every bifurcation is supercritical,
	and each branch either reaches $\eps \to 0$
	or returns to the trivial solution at another bifurcation value.
	For a generic metric,
	exactly one of these two alternatives occurs,
	the branches that return to the trivial solution
	join the bifurcation values in pairs,
	and $\eps_k$ and $\eps_j$ can be joined only if $k - j$ is odd.
	Unlike the one-dimensional case,
	where no branch returns to the trivial solution,
	in higher dimension two consecutive branches may be joined.
	We prove that this happens near every metric $g_0$
	with a double eigenvalue $\lambda_k(g_0) = \lambda_{k+1}(g_0)$
	satisfying an explicit condition on the $L^4$ norm
	restricted to the eigenspace:
	every neighbourhood of $g_0$ contains a nonempty open set of metrics
	for which the branches bifurcating from $\eps_k$ and $\eps_{k+1}$
	form a small closed curve,
	which is a whole connected component of the set of nonconstant solutions.
	We give numerical evidence that this condition is satisfied
	by explicit metrics on the two-sphere.
\end{abstract}

\maketitle


\section{Introduction}%
\label{sec:introduction}

Let $(M^N, g)$ be a closed connected Riemannian manifold,
and let $W(u) = \frac{1}{4}(1 - u^2)^2$
be the balanced double-well potential.
We consider the Allen--Cahn equation
\begin{equation}
	\label{eq:AC}\tag{$AC_{\varepsilon,g}$}
	-\eps^2 \Delta_g u + W'(u) = 0
	\quad \text{on } M,
\end{equation}
where $\eps > 0$ is a parameter
and $W'(u) = u^3 - u$.
Solutions of~\eqref{eq:AC} are the critical points
of the energy
\[
	\mathcal{AC}_\eps(u)
	=
	\int_M
	\Bigl(
		\frac{\eps}{2}|\nabla u|^2
		+ \frac{1}{\eps} W(u)
	\Bigr)
	\dvol_g,
\]
which is the classical diffuse-interface model of phase transitions.
For every $\eps > 0$, the constants $u \equiv 0$ and $u \equiv \pm 1$
are solutions of~\eqref{eq:AC}.
The Morse index $\ind_\eps(u)$ of a solution $u$
is the number of negative eigenvalues,
counted with multiplicity,
of the linearized operator
\[
	L_{\eps, u} \coloneqq -\eps^2\Delta_g + W''(u)
	= -\eps^2 \Delta_g + 3u^2 - 1,
\]
and $u$ is nondegenerate if $0$ is not an eigenvalue of $L_{\eps, u}$.
The constants $\pm 1$ are nondegenerate for every $\eps$,
since $-\Delta_g \geq 0$ (we use the convention $\Delta_g = \dive_g\nabla$),
so that $L_{\eps, \pm 1} = -\eps^2\Delta_g + 2$
has spectrum contained in $[2, +\infty)$ and is invertible,
so nonconstant solutions can accumulate on the constants
only at $u \equiv 0$,
which we call the trivial solution.
The linearized operator at $u \equiv 0$
is $L_{\eps, 0} = -\eps^2\Delta_g - 1$,
whose eigenvalues are $\eps^2\lambda_k - 1$, where
\[
	0 = \lambda_0 < \lambda_1 \leq\lambda_2 \leq\cdots
\]
are the eigenvalues of $-\Delta_g$.
Therefore, the candidate bifurcation values are
\begin{equation}
	\label{eq:bif-values}
	\eps_k \coloneqq \lambda_k^{-1/2},
	\qquad k \geq 1,
\end{equation}
which satisfy $\eps_1 \geq\eps_2 \geq\cdots \to 0$.

The existence and the multiplicity of solutions of~\eqref{eq:AC}
and of its variants
have been studied extensively,
also in connection with minimal hypersurfaces,
which arise as limits of the nodal sets of solutions as $\eps \to 0$
(see, e.g.,~\cite{
	pacard-ritore03,
	hutchinson-tonegawa00,
	guaraco18,
	gaspar-guaraco19,
	chodosh-mantoulidis20,
	bellettini22}).
Lower bounds on the number of solutions,
in terms of the topology of the manifold
or of the spectrum of the Laplacian,
have been obtained by variational and topological methods
in~\cite{
	smith16,
	benci-nardulli-osorio-piccione22,
	andrade-conrado-nardulli-piccione-resende,
	corona-nardulli-oliverbonafoux-orlandi-piccione25,
	andrade-corona-nardulli-piccione-ponciano,
	corona-nardulli-oliverbonafoux-orlandi25}
(see also~\cite{benci-corona-nardulli-osorio-piccione24}).
For instance, Smith~\cite[Theorem~1.1]{smith16} showed that
the number of critical points of the energy
increases each time $\eps$
crosses one of the values~\eqref{eq:bif-values}.
These results, however,
do not describe how the solutions are organized
as $\eps$ varies.
The aim of this paper is to study this organization,
namely the global structure of the branches of nonconstant solutions
that bifurcate from the trivial solution.
In particular, we study whether a branch
that bifurcates from $(0, \eps_k)$
can return to the trivial solution
at a different bifurcation value $\eps_j$.

In dimension one, the answer is negative.
The natural model is the Neumann problem on an interval,
whose complete bifurcation diagram
goes back to Chafee and Infante~\cite{chafee-infante74}:
each branch is a monotone curve
that reaches $\eps \to 0$,
and no branch returns to the trivial solution.
This rigidity comes from Sturm--Liouville theory,
which ties together the index of the eigenvalue,
the number of zeros of the solutions,
and their Morse index,
and these three quantities are constant along the branches.
For the reader's convenience,
we recall this classical picture in Appendix~\ref{sec:one-dimensional},
together with a numerical illustration.

In higher dimension,
the number of zeros has no analogue,
and the Morse index is not controlled along the branches,
so there is no a priori reason
why a branch should not return to the trivial solution.
To make this precise, we denote by
\[
	\mathscr{S}
	\coloneqq
	\overline{
		\bigl\{
			(u, \eps) \in C^{2,\alpha}(M) \times (0, +\infty) :
			u \text{ is a nonconstant solution of~\eqref{eq:AC}}
		\bigr\}
	}
\]
the closure in $C^{2,\alpha}(M) \times (0, +\infty)$
of the set of nonconstant solutions,
where $\alpha \in (0,1)$ is fixed,
and, for $k \geq 1$,
by $\mathscr{C}_k$ the connected component of $\mathscr{S}$
containing $(0, \eps_k)$, whenever this point belongs to $\mathscr{S}$.

Our first result describes $\mathscr{S}$
near the bifurcation points.

\begin{theorem}[Local structure]
	\label{theorem:local}
	Let $(M^N, g)$ be a closed connected Riemannian manifold,
	let $k \geq 1$ be such that $\lambda_k$ is a simple eigenvalue of $-\Delta_g$,
	and let $\varphi_k$ be an eigenfunction associated with $\lambda_k$.
	\begin{enumerate}[label={\rm (\alph*)}]
		\item There is a neighbourhood $V_k$ of $(0, \eps_k)$
			in $C^{2,\alpha}(M) \times (0, +\infty)$
			in which the nonconstant solutions of~\eqref{eq:AC},
			together with $(0, \eps_k)$,
			form a real-analytic curve
			$s \mapsto (u(s), \eps(s))$, $|s| < \delta$,
			with $(u(0), \eps(0)) = (0, \eps_k)$
			and $u(s) = s\varphi_k + \psi(s)$,
			where $\psi(s)$ is $L^2$-orthogonal to $\varphi_k$
			and $\psi(s) = O(s^3)$ in $C^{2,\alpha}(M)$;
			the nonconstant solutions are those with $s \neq 0$.
			Moreover, $u(-s) = -u(s)$ and $\eps(-s) = \eps(s)$.
		\item The bifurcation is supercritical:
			$\eps'(0) = 0$ and
			\begin{equation}
				\label{eq:eps-second}
				\eps''(0)
				=
				-\frac{\int_M \varphi_k^4 \dvol_g}
				{\eps_k\lambda_k \|\varphi_k\|_{L^2}^2}
				< 0,
			\end{equation}
			so that $\eps(s) < \eps_k$ for $s \neq 0$ small.
		\item For $\eps \in (\eps_{k+1}, \eps_k)$,
			the trivial solution $u \equiv 0$ is nondegenerate
			and has Morse index $k + 1$.
		\item For $s \neq 0$ small,
			$u(s)$ is nondegenerate
			and has Morse index $k$.
	\end{enumerate}
\end{theorem}

We say that a metric $g$ has \emph{simple spectrum}
if all the eigenvalues $\lambda_1 < \lambda_2 < \cdots$
of $-\Delta_g$ are simple.
Our second result describes the global structure of $\mathscr{S}$.

\begin{theorem}[Global structure]
	\label{theorem:global}
	Let $(M^N, g)$ be a closed connected Riemannian manifold.
	\begin{enumerate}[label={\rm (\alph*)}]
		\item If $\eps \geq\eps_1$,
			then the only solutions of~\eqref{eq:AC}
			are the constants $0$ and $\pm 1$.
			In particular,
			$\mathscr{S} \subset C^{2,\alpha}(M) \times (0, \eps_1]$.
		\item Assume that $g$ has simple spectrum.
			Then the points of $\mathscr{S}$ that are not nonconstant solutions
			are exactly the points $(0, \eps_j)$, $j \geq 1$,
			and, for every $k \geq 1$,
			$\mathscr{C}_k$ satisfies
			at least one of the following conditions:
			\begin{enumerate}[label={\rm (\roman*)}]
				\item there exists a sequence $(u_n, \sigma_n) \in \mathscr{C}_k$
					with $\sigma_n \to 0^+$;
				\item $\mathscr{C}_k$ contains $(0, \eps_j)$ for some $j \neq k$.
			\end{enumerate}
	\end{enumerate}
\end{theorem}

Part~(a) follows from the Poincar\'e inequality,
and part~(b) from the global bifurcation theorem
of Rabinowitz~\cite{rabinowitz71},
once the compactness of the set of solutions
on compact intervals of $\eps$ is established.

\begin{figure}[!htbp]
	\centering
	\includegraphics[width=0.80\textwidth]{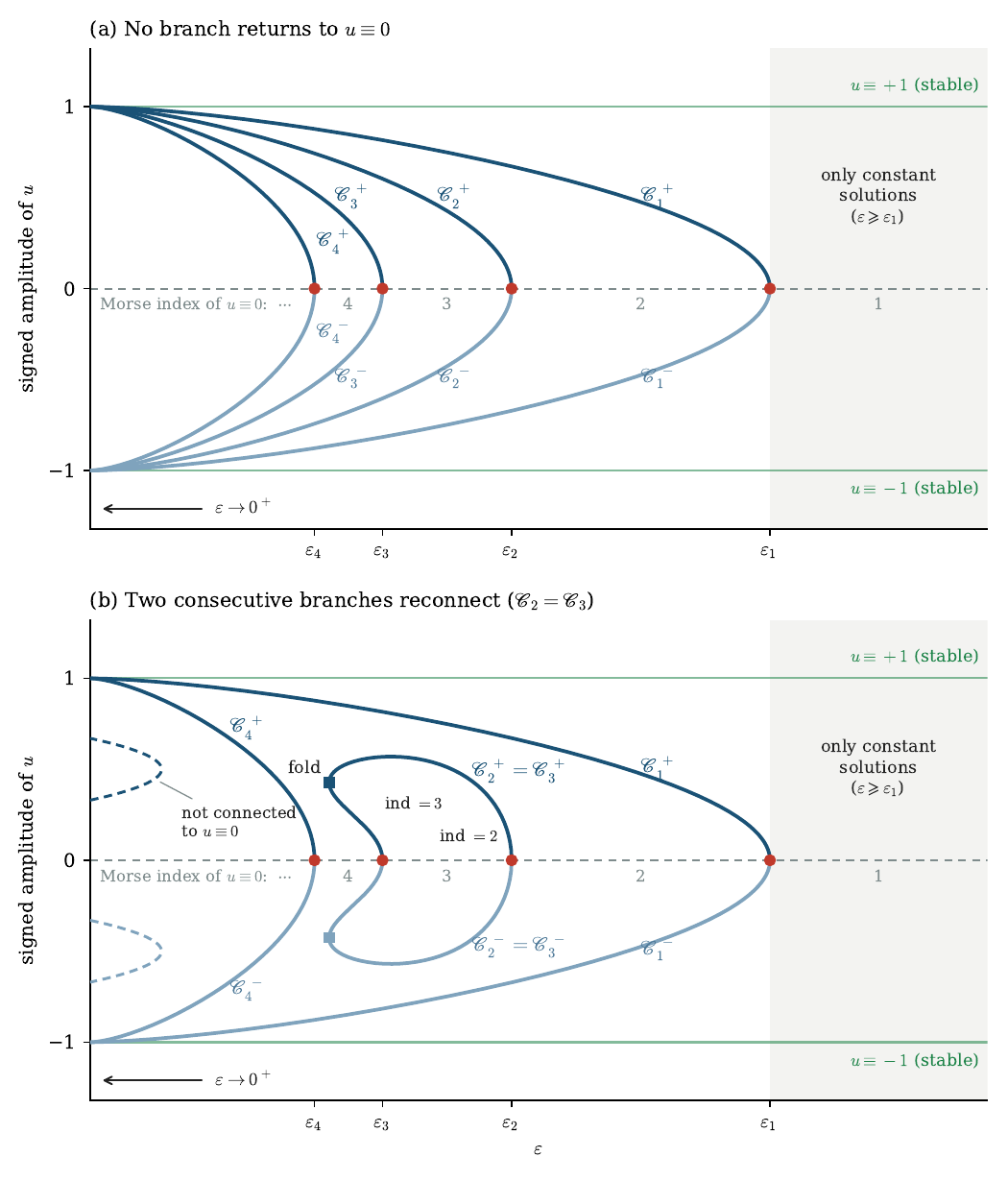}
	\caption{Schematic bifurcation diagrams
		for a metric with simple spectrum;
		the vertical axis is a signed amplitude of $u$,
		and the Morse index of the trivial solution
		is indicated below the dashed line.
		At each $\eps_k$ a supercritical pair of branches emanates,
		with Morse index $k$ near the bifurcation point,
		and only constant solutions exist for $\eps \geq\eps_1$;
		$\mathscr{C}_k^\pm$ denote the continuations
		of the two halves $s > 0$ and $s < 0$
		of the local curve of Theorem~\ref{theorem:local}.
		(a)~No branch returns to the trivial solution,
		and each branch reaches $\eps \to 0$.
		(b)~Two consecutive branches are joined by a loop with a fold,
		as in Theorem~\ref{theorem:reconnection},
		where the loop is a whole connected component of $\mathscr{S}$;
		the dashed curves represent possible components of nonconstant solutions
		that do not meet the trivial solution
		(see Remark~\ref{remark:detached}).
		Both pictures are schematic:
		the shape of the branches
		away from the bifurcation points is not known.}
	\label{fig:bifurcation}
\end{figure}

Theorems~\ref{theorem:local} and~\ref{theorem:global}
are compatible with two very different global pictures,
represented in Figure~\ref{fig:bifurcation}.
In both, a supercritical pair of branches emanates from each bifurcation value $\eps_k$,
with Morse index $k$ near the bifurcation point,
while the trivial solution has Morse index $k + 1$ for $\eps \in (\eps_{k+1}, \eps_k)$.
In the first picture,
which is the only one for the one-dimensional Neumann problem,
every branch reaches $\eps \to 0$.
In the second one,
some branches return to the trivial solution.

Theorem~\ref{theorem:global}(b) does not exclude that
both conditions~(i) and~(ii) hold for the same branch:
a branch might, for instance,
return to the trivial solution
and contain a secondary bifurcation point
from which another branch reaches $\eps \to 0$.
Our third result shows that this does not happen for a generic metric:
the two conditions are mutually exclusive,
and the connected components of $\mathscr{S}$ have a simple structure.

\begin{theorem}[Generic structure]
	\label{theorem:generic}
	Let $M$ be a closed connected manifold of dimension $N \geq 2$.
	There exists a residual subset $\mathscr{G}_{\mathrm{s}}$
	of the space of smooth metrics on $M$,
	with the $C^\infty$ topology,
	formed by metrics with simple spectrum,
	such that for every $g \in \mathscr{G}_{\mathrm{s}}$
	the following holds:
	\begin{enumerate}[label={\rm (\alph*)}]
		\item The set $\mathscr{S}$ is an embedded real-analytic submanifold of dimension one
			of $C^{2,\alpha}(M) \times (0, +\infty)$,
			and each of its connected components
			is diffeomorphic either to a circle or to $\R$.
		\item For every $k \geq 1$, exactly one of the following holds:
			\begin{enumerate}[label={\rm (\roman*)}]
				\item $\mathscr{C}_k$ is diffeomorphic to $\R$,
					it contains no bifurcation point other than $(0, \eps_k)$,
					and $\eps \to 0$ along both ends of $\mathscr{C}_k$;
				\item $\mathscr{C}_k$ is diffeomorphic to a circle,
					and it contains exactly one bifurcation point $(0, \eps_j)$
					other than $(0, \eps_k)$;
					moreover, $k - j$ is odd.
			\end{enumerate}
	\end{enumerate}
	In particular, for every $g \in \mathscr{G}_{\mathrm{s}}$ and every $k \geq 1$,
	exactly one of the conditions {\rm (i)} and {\rm (ii)}
	of Theorem~\ref{theorem:global}{\rm (b)} holds.
\end{theorem}

A version of the parity of $k - j$ holds for every metric with simple spectrum,
for the branches along which $\eps$ is bounded away from $0$
(see Remark~\ref{remark:dancer}).

Our fourth result shows that the second picture of Figure~\ref{fig:bifurcation} occurs
in higher dimension,
near every metric with a double eigenvalue
satisfying an explicit condition on its eigenfunctions.
For a metric $g$ on $M$,
we write $\lambda_k(g)$ for the eigenvalues of $-\Delta_g$
and $\eps_k(g) \coloneqq \lambda_k(g)^{-1/2}$.

\begin{theorem}[Reconnection near a double eigenvalue]
	\label{theorem:reconnection}
	Let $M$ be a closed connected manifold of dimension $N \geq 2$,
	let $k \geq 1$,
	and let $g_0$ be a smooth metric on $M$
	such that $\lambda_k(g_0) = \lambda_{k+1}(g_0)$
	is an eigenvalue of $-\Delta_{g_0}$ of multiplicity exactly two.
	Assume that there exist eigenfunctions $\varphi_a$ and $\varphi_b$
	associated with this eigenvalue,
	orthonormal in $L^2(M, g_0)$,
	such that the function
	\begin{equation}
		\label{eq:p-theta}
		p(\theta)
		\coloneqq
		\frac{1}{4}
		\int_M
		(\cos\theta\, \varphi_a + \sin\theta\, \varphi_b)^4
		\dvol_{g_0},
		\qquad \theta \in \R,
	\end{equation}
	satisfies $p'(\theta) < 0$ for every $\theta \in [0, \pi/2]$.
	Then every neighbourhood of $g_0$ in the $C^\infty$ topology
	contains a nonempty open set $\mathscr{U}$ of smooth metrics
	such that, for every $g \in \mathscr{U}$,
	the following holds for the equation~\eqref{eq:AC} on $(M, g)$:
	\begin{enumerate}[label={\rm (\roman*)}]
		\item The points $(0, \eps_k(g))$ and $(0, \eps_{k+1}(g))$
			belong to $\mathscr{S}$,
			and $\mathscr{C}_k = \mathscr{C}_{k+1}$
			is a compact real-analytic closed curve
			in $C^{2,\alpha}(M) \times (0, +\infty)$,
			made of small solutions:
			as $g \to g_0$ in $\mathscr{U}$,
			it shrinks to the point $(0, \eps_k(g_0))$.
			In particular, no solution on $\mathscr{C}_k$ reaches $\eps \to 0$.
		\item Every point of $\mathscr{C}_k$
			other than $(0, \eps_k(g))$ and $(0, \eps_{k+1}(g))$
			is a transversal nonconstant solution,
			in the sense of Definition~\ref{definition:transversal},
			and the minimum of $\eps$ on $\mathscr{C}_k$
			is smaller than $\eps_{k+1}(g)$.
	\end{enumerate}
\end{theorem}

The hypothesis on $p$ has a simple origin.
For a metric $g$ close to $g_0$,
after a Lyapunov--Schmidt reduction onto the plane
spanned by the eigenfunctions of $\lambda_k(g)$ and $\lambda_{k+1}(g)$,
and a rescaling by the relative spectral gap
$d_g \coloneqq (\lambda_{k+1}(g) - \lambda_k(g))/\lambda_k(g)$,
the problem converges as $g \to g_0$
to a gradient system in the plane,
whose potential in polar coordinates $(r, \theta)$
is $r^4 p(\theta) - \frac{r^2}{2}(m - \sin^2\theta)$,
where $m$ is the rescaled parameter.
Its nontrivial zeros in the quadrant between $\varphi_a$ and $\varphi_b$
satisfy $r^2 = -\sin 2\theta / (2p'(\theta))$ and $m = m(\theta)$.
If $p' < 0$ on $[0, \pi/2]$,
they form a bounded arc of nondegenerate zeros
joining the two bifurcation points,
which persists for $g$ close to $g_0$ together with its local uniqueness;
if $p'(0)\,p'(\pi/2) \neq 0$
and $p' < 0$ on $[0, \pi/2]$
holds for neither choice of the sign of $\varphi_b$,
there is no such arc
(Remark~\ref{remark:no-loop}).

The open set $\mathscr{U}$ contains, for instance,
the metrics $g_0 + th$ with $t > 0$ small,
for a suitable smooth symmetric $2$-tensor $h$
(Lemma~\ref{lemma:splitting}),
and it is formed by metrics close to $g_0$
for which the eigenfunctions of $\lambda_k(g)$ and $\lambda_{k+1}(g)$
are close to $\varphi_a$ and $\varphi_b$, respectively.
The conclusion does not hold on a whole neighbourhood of $g_0$:
for the metrics $g_0 - th$, $t > 0$,
on the other side of the eigenvalue crossing,
no small loop forms
(Remark~\ref{remark:one-side}).

\begin{remark}
	\label{remark:reconnection}
	The hypothesis of Theorem~\ref{theorem:reconnection}
	is a condition on $g_0$ alone.
	Let $E$ be the eigenspace of the double eigenvalue,
	$S(E)$ its unit circle in $L^2(M, g_0)$,
	and $p_0(\varphi) \coloneqq \frac{1}{4}\|\varphi\|_{L^4(M, g_0)}^4$ for $\varphi \in S(E)$,
	so that $p(\theta) = p_0(\cos\theta\,\varphi_a + \sin\theta\,\varphi_b)$.
	The hypothesis says that $p_0$ is strictly decreasing
	along the quarter-circle of $S(E)$ going from $\varphi_a$ to $\varphi_b$.
	Since changing the orthonormal basis of $E$
	shifts the variable $\theta$ and possibly reverses its orientation,
	eigenfunctions $\varphi_a$ and $\varphi_b$
	as in Theorem~\ref{theorem:reconnection} exist
	if and only if $p_0$ has no critical point
	on some closed quarter-circle of $S(E)$,
	that is, on some arc of length $\pi/2$.
	Since $p'(0) = \int_M \varphi_a^3\varphi_b \dvol_{g_0}$
	and $p'(\pi/2) = -\int_M \varphi_a\varphi_b^3 \dvol_{g_0}$,
	a necessary condition is that these two integrals
	are nonzero and have opposite signs.
	Moreover, if an isometry of $g_0$ acts on $E$
	other than as $\pm\mathrm{Id}$,
	then the hypothesis fails for every choice of $(\varphi_a, \varphi_b)$:
	such an isometry acts on $E$
	as an element of $\mathrm{O}(2)$ that preserves $p_0$,
	and one checks that $p_0$ has a critical point
	on every closed quarter-circle of $S(E)$.
\end{remark}

Theorems~\ref{theorem:generic} and~\ref{theorem:reconnection} together
show that the second alternative of Theorem~\ref{theorem:generic}(b)
is not empty.

\begin{corollary}
	\label{corollary:generic-circle}
	Under the hypotheses of Theorem~\ref{theorem:reconnection},
	the metrics of $\mathscr{U}$
	that belong to the residual set $\mathscr{G}_{\mathrm{s}}$ of Theorem~\ref{theorem:generic}
	form a dense subset of $\mathscr{U}$,
	and for each of them $\mathscr{C}_k = \mathscr{C}_{k+1}$
	is a circle as in Theorem~\ref{theorem:generic}(b)(ii).
\end{corollary}

Theorem~\ref{theorem:reconnection} would be empty
if no metric $g_0$ satisfied its hypothesis.
In Section~\ref{sec:numerics} we give numerical evidence
that such metrics exist on the two-sphere:
we find a metric conformal to the round one,
with $\lambda_4 = \lambda_5$,
for which the hypothesis holds,
and we follow the loop by continuation,
in agreement with the asymptotic description of Section~\ref{sec:reconnection};
we do not have a proof of the existence of such metrics.

We briefly discuss what our results leave open.
Conditions on the metric ensuring that no branch
returns to the trivial solution are not known.
If all the nonconstant solutions on $\mathscr{C}_k$ were nondegenerate,
the implicit function theorem
and the compactness of the set of solutions
would make the branch a graph over the interval $(0, \eps_k)$,
as in dimension one.
Theorem~\ref{theorem:reconnection} shows that the nondegeneracy fails
on a nonempty open set of metrics near every metric $g_0$ as above.
A proof of the existence of such a metric $g_0$,
for instance on the two-sphere,
would complete the picture.
We also do not know whether the reconnection of branches
can occur far from the metrics with a double eigenvalue,
for instance with loops of large amplitude.
Finally, it would be interesting to describe
the limit of the nodal sets along a branch that reaches $\eps \to 0$:
unlike in dimension one,
it is not expected to be the nodal set of $\varphi_k$,
but, under energy bounds, a minimal hypersurface
(see, e.g.,~\cite{hutchinson-tonegawa00,guaraco18,chodosh-mantoulidis20}).

When the spectrum is not simple because of symmetries,
the bifurcation is described by equivariant methods.
On the round three-sphere,
the first two bifurcation points were described
by Caju, Gaspar, Guaraco and Matthiesen
in~\cite[Theorems~2.8 and~2.11]{caju-gaspar-guaraco-matthiesen22},
and solutions of~\eqref{eq:AC} in the presence of symmetries
were constructed in~\cite{caju-gaspar23}.
To our knowledge,
complete bifurcation diagrams are known only in dimension one,
for the equation itself~\cite{chafee-infante74}
and for a nonlocal variant~\cite{mori-kuto-tsujikawa-yotsutani20}.
Lower bounds for the Morse index of solutions as $\eps \to 0$,
in terms of the index of the limit interface,
were obtained in~\cite[Theorem~2]{le11} and~\cite[Theorem~A]{hiesmayr18},
and upper bounds in dimension three in~\cite{chodosh-mantoulidis20}.

Finally, the interaction of modes near a multiple eigenvalue,
which may connect branches emanating from nearby simple eigenvalues,
is classical in bifurcation theory.
The bifurcation from a double eigenvalue
for problems with an odd nonlinearity
goes back to McLeod and Sattinger~\cite{mcleod-sattinger73},
and the perturbation of a double eigenvalue by additional parameters,
with the resulting secondary bifurcations and reconnections of branches,
was studied, in various settings,
in~\cite{keener74,chow-hale-malletparet75,golubitsky-schaeffer79,shearer80}.
In this language,
the limiting system of Section~\ref{sec:reconnection}
is the normal form of a two-mode interaction
in the presence of the sole symmetry $u \mapsto -u$,
unfolded by the spectral gap.
The contribution of Theorem~\ref{theorem:reconnection}
is an explicit criterion for the reconnection,
in terms of the $L^4$ norm on the eigenspace,
together with the identification of the reconnected branches
with a whole connected component of $\mathscr{S}$,
and the fact that,
with the metric as unfolding parameter,
the reconnection occurs on a nonempty open set of metrics.

The remainder of this paper is organized as follows.
In Section~\ref{sec:global-local}
we prove the a priori bounds
and the compactness of the set of solutions,
and then Theorems~\ref{theorem:local} and~\ref{theorem:global}.
Section~\ref{sec:generic} is devoted to the proof of Theorem~\ref{theorem:generic}.
In Section~\ref{sec:reconnection}
we prove Theorem~\ref{theorem:reconnection} and Corollary~\ref{corollary:generic-circle},
and in Section~\ref{sec:numerics}
we give numerical evidence on the two-sphere.
Appendix~\ref{sec:one-dimensional} recalls the one-dimensional case.

\section{Local and global bifurcation}%
\label{sec:global-local}

Throughout the paper,
$(M^N, g)$ is a closed connected Riemannian manifold
with a smooth metric, unless otherwise stated,
$\alpha \in (0,1)$ is fixed,
and a solution of~\eqref{eq:AC} is a function $u \in C^2(M)$
satisfying~\eqref{eq:AC} pointwise.
For a smooth metric,
every solution is smooth by elliptic regularity.
We use the convention $\Delta_g = \dive_g \nabla$,
so that $-\Delta_g \geq 0$,
and we denote by $\varphi_k$ an eigenfunction of $-\Delta_g$
associated with $\lambda_k$.
Inner products and norms in $L^2(M)$ are taken with respect to $\dvol_g$.
We write~\eqref{eq:AC} as $F(u, \eps) = 0$, where
\[
	F \colon C^{2,\alpha}(M) \times (0, +\infty) \to C^{0,\alpha}(M),
	\qquad
	F(u, \eps) \coloneqq -\eps^2 \Delta_g u + W'(u).
\]
The map $F$ is polynomial in $(u, \eps)$, hence real-analytic,
and satisfies $F(0, \eps) = 0$ and $F(-u, \eps) = -F(u, \eps)$;
moreover, $D_u F(u, \eps) = L_{\eps, u}$
and $\partial_\eps F(u, \eps) = -2\eps\Delta_g u$.
We write $L_\eps \coloneqq L_{\eps, 0} = -\eps^2\Delta_g - 1$.
When we need to stress the dependence on the metric,
we write $F_g$ instead of $F$.

In this section we prove Theorems~\ref{theorem:local} and~\ref{theorem:global},
using the classical theory of bifurcation from simple eigenvalues
of Crandall and Rabinowitz~\cite{crandall-rabinowitz71}
and Rabinowitz~\cite{rabinowitz71}
(see~\cite{kielhoefer12} for a modern account):
Theorem~\ref{theorem:local} follows from the Crandall--Rabinowitz theorem
and an expansion of the equation along the local curve,
and Theorem~\ref{theorem:global}(b) from the global bifurcation theorem of Rabinowitz.

\begin{proposition}
	\label{proposition:compactness}
	Every solution $u$ of~\eqref{eq:AC} satisfies $|u(x)| \leq 1$ for every $x \in M$.
	Moreover, for every $0 < a < b < +\infty$, the set
	\[
		\mathscr{S}_{[a,b]}
		\coloneqq
		\bigl\{
			(u, \eps) \in \mathscr{S} : \eps \in [a, b]
		\bigr\}
	\]
	is compact in $C^{2,\alpha}(M) \times [a, b]$.
\end{proposition}

\begin{proof}
	Let $u$ be a solution,
	and let $x_0$ be a maximum point of $u$.
	Then $\Delta_g u(x_0) \leq 0$,
	so that $W'(u(x_0)) = \eps^2 \Delta_g u(x_0) \leq 0$.
	Since $W'(t) = t(t-1)(t+1) > 0$ for $t > 1$,
	we obtain $u(x_0) \leq 1$.
	The same argument at a minimum point gives $u \geq-1$.

	Let now $(u, \eps)$ be a solution with $\eps \in [a, b]$,
	and write~\eqref{eq:AC} as $-\Delta_g u = f$,
	with $f \coloneqq \eps^{-2}(u - u^3)$.
	Since $|u| \leq 1$, one has $\|f\|_{L^\infty} \leq C(a)$,
	and the Calder\'on--Zygmund estimates,
	together with $\|u\|_{L^\infty} \leq 1$,
	give a bound for $u$ in $W^{2,q}(M)$ for every $q < \infty$,
	hence in $C^{1,\beta}(M)$ for a fixed $\beta \in (\alpha, 1)$,
	by the Sobolev embedding.
	Then $f$ is bounded in $C^{0,\beta}(M)$,
	and the Schauder estimates give a bound for $u$ in $C^{2,\beta}(M)$,
	with a constant depending only on $(M, g)$, $a$ and $\beta$.

	Let $(u_n, \sigma_n)$ be a sequence in $\mathscr{S}_{[a,b]}$.
	Every element of $\mathscr{S}$ is a solution of~\eqref{eq:AC},
	since $\mathscr{S}$ is the closure of a set of solutions.
	By the previous bound and the compactness of the embedding
	$C^{2,\beta}(M) \hookrightarrow C^{2,\alpha}(M)$,
	up to a subsequence $u_n \to u$ in $C^{2,\alpha}(M)$
	and $\sigma_n \to \sigma \in [a,b]$.
	Since $\mathscr{S}$ is closed,
	$(u, \sigma) \in \mathscr{S}_{[a,b]}$.
\end{proof}

\begin{proof}[Proof of Theorem~\ref{theorem:local}]
	For any $k\in\mathbb{N}$, let us consider
	\[
		X_k
		\coloneqq
		\Bigl\{
			\psi \in C^{2,\alpha}(M) :
			\int_M \psi\varphi_k \dvol_g = 0
		\Bigr\}.
	\]

	For part~(a),
	since $\lambda_k$ is simple,
	the kernel of $D_u F(0, \eps_k) = L_{\eps_k}$
	is spanned by $\varphi_k$,
	and by the Fredholm alternative its range is
	$\{f \in C^{0,\alpha}(M) : \int_M f\varphi_k \dvol_g = 0\}$,
	which has codimension one.
	The mixed derivative satisfies
	\[
		D_\eps D_u F(0, \eps_k)[\varphi_k]
		= -2\eps_k\Delta_g\varphi_k
		= 2\eps_k\lambda_k\varphi_k,
	\]
	which does not belong to this range.
	By the Crandall--Rabinowitz theorem~\cite[Theorem~1.7]{crandall-rabinowitz71},
	there exist $\delta > 0$ and real-analytic maps
	$\eps \colon (-\delta, \delta) \to (0, +\infty)$
	and $\psi \colon (-\delta, \delta) \to X_k$,
	with $\eps(0) = \eps_k$ and $\psi(0) = \psi'(0) = 0$,
	such that $F(s\varphi_k + \psi(s), \eps(s)) = 0$ for $|s| < \delta$,
	and a neighbourhood $V_k$ of $(0, \eps_k)$
	such that every solution $(u, \eps) \in V_k$ of $F = 0$ with $u \not\equiv 0$
	is of the form $(s\varphi_k + \psi(s), \eps(s))$
	for some $0 < |s| < \delta$;
	the curve is real-analytic since $F$ is real-analytic
	(see~\cite[Section~I.5]{kielhoefer12}).
	Since constants are orthogonal to $\varphi_k$
	and $\int_M (s\varphi_k + \psi(s))\varphi_k \dvol_g = s\|\varphi_k\|_{L^2}^2$,
	the function $s\varphi_k + \psi(s)$ is nonconstant for $s \neq 0$.
	Since $F(-u, \eps) = -F(u, \eps)$,
	for $|s|$ small the pair $(-s\varphi_k - \psi(s), \eps(s))$
	is a solution in $V_k$,
	so it equals $(s'\varphi_k + \psi(s'), \eps(s'))$ for some $s'$,
	and taking the $L^2$ product with $\varphi_k$ gives $s' = -s$.
	Hence, after decreasing $\delta$,
	$\eps$ is even and $\psi$ is odd,
	and since $\psi'(0) = 0$, one has $\psi(s) = O(s^3)$.

	For part~(b), write $u(s) \coloneqq s\varphi_k + \psi(s)$.
	By part~(a),
	$\eps(s)^2 = \eps_k^2 + \eps_k\eps''(0) s^2 + O(s^4)$,
	and using $L_{\eps_k}\varphi_k = 0$,
	$-\Delta_g\varphi_k = \lambda_k\varphi_k$
	and $\psi(s) = O(s^3)$, we obtain
	\begin{align*}
		0
		= F(u(s), \eps(s))
		&= L_{\eps_k} u(s) - \bigl(\eps(s)^2 - \eps_k^2\bigr) \Delta_g u(s) + u(s)^3
		\\
		&= L_{\eps_k} \psi(s)
		+ s^3 \bigl( \eps_k\lambda_k\eps''(0)\varphi_k + \varphi_k^3 \bigr)
		+ O(s^5)
	\end{align*}
	in $C^{0,\alpha}(M)$.
	We multiply by $\varphi_k$ and integrate.
	Since $L_{\eps_k}$ is symmetric and $L_{\eps_k}\varphi_k = 0$,
	the first term does not contribute, and we obtain
	\[
		s^3
		\Bigl(
			\eps_k\lambda_k \|\varphi_k\|_{L^2}^2\, \eps''(0)
			+ \int_M \varphi_k^4 \dvol_g
		\Bigr)
		+ O(s^5) = 0.
	\]
	Dividing by $s^3$ and letting $s \to 0$ gives~\eqref{eq:eps-second},
	and $\eps(s) = \eps_k + \frac{1}{2}\eps''(0)s^2 + O(s^4) < \eps_k$
	for $s \neq 0$ small.

	For part~(c),
	the eigenvalues of $L_\eps$ are $\eps^2\lambda_j - 1$, $j \geq 0$.
	The one with $j = 0$ is $-1$,
	and for $j \geq 1$ one has $\eps^2\lambda_j - 1 < 0$ if and only if $\eps < \eps_j$.
	Hence, for $\eps \in (\eps_{k+1}, \eps_k)$,
	the negative eigenvalues are those with $0 \leq j \leq k$,
	and none vanishes.

	For part~(d),
	set $L(s) \coloneqq L_{\eps(s), u(s)} = -\eps(s)^2\Delta_g + 3u(s)^2 - 1$,
	which is a real-analytic family of self-adjoint operators in $L^2(M)$
	with domain $H^2(M)$,
	with discrete spectrum bounded from below.
	By part~(a),
	\[
		L(s) = L_{\eps_k} + s^2 B + O(s^4),
		\qquad
		B \coloneqq -\eps_k\eps''(0)\Delta_g + 3\varphi_k^2,
	\]
	in the norm of bounded operators from $H^2(M)$ to $L^2(M)$.
	The eigenvalues of $L_{\eps_k}$ are $\lambda_j/\lambda_k - 1$,
	so, since $\lambda_k$ is simple,
	exactly $k$ of them are negative,
	namely those with $0 \leq j \leq k-1$,
	the eigenvalue $0$ is simple with eigenfunction $\varphi_k$,
	and the others are positive.
	By the perturbation theory of self-adjoint holomorphic families~\cite[Section~VII.3.1 and Theorem~VII.3.9]{kato95},
	for $|s|$ small the operator $L(s)$ has exactly $k$ negative eigenvalues
	close to those of $L_{\eps_k}$,
	one simple eigenvalue $\nu(s)$ close to $0$,
	and all the other eigenvalues bounded below by a positive constant.
	Moreover, by the first-order perturbation formula,
	\[
		\nu(s)
		= s^2 \frac{\int_M \varphi_k B\varphi_k \dvol_g}{\|\varphi_k\|_{L^2}^2}
		+ O(s^4),
	\]
	and by~\eqref{eq:eps-second}
	\[
		\int_M \varphi_k B\varphi_k \dvol_g
		= \eps_k\lambda_k\eps''(0)\|\varphi_k\|_{L^2}^2
		+ 3\int_M \varphi_k^4 \dvol_g
		= 2\int_M \varphi_k^4 \dvol_g.
	\]
	Therefore $\nu(s) > 0$ for $s \neq 0$ small,
	so $u(s)$ is nondegenerate and $\ind_{\eps(s)}(u(s)) = k$.
\end{proof}

\begin{proof}[Proof of Theorem~\ref{theorem:global}]
	We first prove part~(a).
	Let $u$ be a solution,
	and write $u = \bar u + \phi$,
	where $\bar u$ is the mean value of $u$
	and $\phi$ has zero mean.
	Multiplying~\eqref{eq:AC} by $\phi$
	and integrating by parts,
	since $W'(\bar u)$ is constant we obtain
	\begin{align*}
		\eps^2 \int_M |\nabla\phi|^2 \dvol_g
		&=
		-\int_M \bigl(W'(u) - W'(\bar u)\bigr)(u - \bar u) \dvol_g
		\\
		&=
		\int_M \phi^2 \dvol_g
		- \int_M (u^3 - \bar u^3)(u - \bar u) \dvol_g.
	\end{align*}
	The last integrand is nonnegative,
	and it is positive on the set $\{\phi \neq 0\}$.
	If $u$ is not constant,
	this set is a nonempty open set,
	and the Poincar\'e inequality
	$\lambda_1 \int_M \phi^2 \dvol_g \leq\int_M |\nabla \phi|^2 \dvol_g$
	gives $\eps^2 \lambda_1 < 1$, that is, $\eps < \eps_1$.
	Hence, if $\eps \geq\eps_1$,
	every solution is a constant $c$ with $W'(c) = 0$.
	The last assertion of part~(a) follows since $\mathscr{S}$
	is the closure of the set of nonconstant solutions.

	To prove part~(b), assume that $g$ has simple spectrum.

	We first show that the points of $\mathscr{S}$ that are not nonconstant solutions
	are the points $(0, \eps_j)$, $j \geq 1$.
	Every element of $\mathscr{S}$ is a solution of~\eqref{eq:AC}.
	Let $(u_n, \eps^{(n)})$ be nonconstant solutions
	converging to $(u, \eps)$, with $u$ constant.
	Then $\eps \leq \eps_1$ by part~(a),
	and $u \equiv c$ with $c \in \{0, \pm 1\}$.
	The partial derivative $D_u F(c, \eps) = -\eps^2\Delta_g + W''(c)$
	is an isomorphism if $c = \pm 1$, since $W''(\pm 1) = 2$,
	and if $c = 0$ and $\eps \notin \{\eps_j : j \geq 1\}$.
	In these cases, by the implicit function theorem,
	the only solutions of $F = 0$ near $(c, \eps)$
	are the pairs $(c, \eps')$,
	which contradicts the fact that $u_n$ is not constant.
	Hence $c = 0$ and $\eps = \eps_j$ for some $j \geq 1$.
	Conversely, each $(0, \eps_j)$ belongs to $\mathscr{S}$
	by Theorem~\ref{theorem:local}(a).

	We now apply the global bifurcation theorem of Rabinowitz,
	in the parameter $\lambda = \eps^{-2}$,
	so that~\eqref{eq:AC} reads
	\begin{equation}
		\label{eq:AC-lambda}
		-\Delta_g u = \lambda (u - u^3)
		\quad \text{on } M,
	\end{equation}
	and the bifurcation values~\eqref{eq:bif-values}
	correspond to $\lambda = \lambda_k$.
	Since the values $\lambda \leq 0$ do not correspond to any $\eps$,
	we must show that the component given by the theorem
	does not reach them.
	Let $K \coloneqq (-\Delta_g + 1)^{-1}$.
	By the Schauder estimates,
	$K$ is bounded from $C^{2,\alpha}(M)$ to $C^{4,\alpha}(M)$,
	hence compact from $C^{2,\alpha}(M)$ to itself.
	Adding $u$ to both sides of~\eqref{eq:AC-lambda}
	and applying $K$,
	the pair $(u, \lambda) \in C^{2,\alpha}(M) \times \R$
	solves~\eqref{eq:AC-lambda} if and only if
	\begin{equation}
		\label{eq:fixed-point}
		u = \mu K u + H(\mu, u),
		\qquad
		\text{where }
		\mu \coloneqq 1 + \lambda
		\text{ and }
		H(\mu, u) \coloneqq -(\mu - 1) K(u^3).
	\end{equation}
	Since $C^{2,\alpha}(M)$ is a Banach algebra,
	$H$ is compact,
	and $\|H(\mu, u)\|_{C^{2,\alpha}} \leq C|\mu - 1|\, \|u\|_{C^{2,\alpha}}^3$,
	so that $H(\mu, u) = o(\|u\|_{C^{2,\alpha}})$ as $u \to 0$,
	uniformly for $\mu$ in bounded sets.
	The equation $u = \mu K u$ is equivalent to $-\Delta_g u = (\mu - 1)u$,
	so the characteristic values of $K$ are the numbers $\mu_j \coloneqq 1 + \lambda_j$, $j \geq 0$,
	and $\ker(\mathrm{Id} - \mu_j K)$ is spanned by $\varphi_j$,
	where $\varphi_0$ is constant.
	If $(\mathrm{Id} - \mu_j K)^2 w = 0$,
	then $(\mathrm{Id} - \mu_j K) w = t\varphi_j$ for some $t \in \R$,
	and since $K$ is symmetric in $L^2(M)$,
	\[
		t \|\varphi_j\|_{L^2}^2
		=
		\int_M \varphi_j (\mathrm{Id} - \mu_j K) w \dvol_g
		=
		\int_M w (\mathrm{Id} - \mu_j K) \varphi_j \dvol_g
		= 0.
	\]
	Hence $t = 0$,
	and each $\mu_j$ is a characteristic value of algebraic multiplicity one.
	By the global bifurcation theorem of Rabinowitz~\cite[Theorem~1.3]{rabinowitz71},
	in the variable $\lambda = \mu - 1$,
	the connected component $\mathscr{C}_k^\R$ containing $(0, \lambda_k)$
	of the closure $\mathscr{S}_\R$ in $C^{2,\alpha}(M) \times \R$
	of the set of solutions $(u, \lambda)$ of~\eqref{eq:AC-lambda}
	with $u \not\equiv 0$
	is unbounded in $C^{2,\alpha}(M) \times \R$,
	or it contains a point $(0, \lambda_j)$ with $j \geq 0$ and $j \neq k$.

	Let $\overline{\mathscr{N}}$ be the image of $\mathscr{S}$
	under the homeomorphism $(u, \eps) \mapsto (u, \eps^{-2})$
	of $C^{2,\alpha}(M) \times (0, +\infty)$.
	By part~(a),
	$\overline{\mathscr{N}} \subset \{\lambda \geq \lambda_1\}$,
	so $\overline{\mathscr{N}}$ is closed in $C^{2,\alpha}(M) \times \R$,
	and it is contained in $\mathscr{S}_\R$.
	We show that $\mathscr{S}_\R \setminus \overline{\mathscr{N}}$ is closed.
	Let $(u_n, \lambda^{(n)})$
	be a sequence in $\mathscr{S}_\R \setminus \overline{\mathscr{N}}$
	converging to $(u, \lambda)$,
	and assume by contradiction that $(u, \lambda) \in \overline{\mathscr{N}}$.
	Then $\lambda \geq \lambda_1 > 0$, so $\lambda^{(n)} > 0$ for $n$ large,
	and since $(u_n, \lambda^{(n)}) \notin \overline{\mathscr{N}}$,
	each $u_n$ is a constant $c_n \in \{0, \pm 1\}$.
	The limit $u$ is constant,
	so, by the first part of the proof,
	$u \equiv 0$ and $\lambda = \lambda_j$ for some $j \geq 1$,
	and $u_n \equiv 0$ for $n$ large.
	By the implicit function theorem applied to~\eqref{eq:AC-lambda},
	a point $(0, \lambda')$ belongs to $\mathscr{S}_\R$
	only if $\lambda' \in \{\lambda_i : i \geq 0\}$,
	which is a discrete set.
	Hence $\lambda^{(n)} = \lambda_j$ for $n$ large,
	that is, $(u_n, \lambda^{(n)}) = (0, \lambda_j) \in \overline{\mathscr{N}}$,
	a contradiction.
	Therefore $\overline{\mathscr{N}}$ is open and closed in $\mathscr{S}_\R$,
	and since $\mathscr{C}_k^\R$ is connected and meets $\overline{\mathscr{N}}$,
	one has $\mathscr{C}_k^\R \subset \overline{\mathscr{N}}$,
	so that $\mathscr{C}_k^\R$ is the connected component of $\overline{\mathscr{N}}$
	containing $(0, \lambda_k)$,
	and its image under the above homeomorphism is $\mathscr{C}_k$.

	If $\mathscr{C}_k^\R$ contains $(0, \lambda_j)$ with $j \neq k$,
	then $j \geq 1$,
	because $\lambda \geq \lambda_1$ on $\overline{\mathscr{N}}$,
	and condition~(ii) holds.
	Assume now that $\mathscr{C}_k^\R$ is unbounded,
	and that $\lambda \leq \Lambda$ on $\mathscr{C}_k^\R$
	for some $\Lambda > \lambda_1$.
	Then $\mathscr{C}_k \subset \mathscr{S}_{[\Lambda^{-1/2}, \eps_1]}$,
	which is compact by Proposition~\ref{proposition:compactness},
	so $\mathscr{C}_k^\R$ is bounded, a contradiction.
	Therefore $\lambda$ is unbounded on $\mathscr{C}_k^\R$,
	which is condition~(i).
\end{proof}

\section{Generic structure of the branches}%
\label{sec:generic}

In this section we prove Theorem~\ref{theorem:generic}.
Throughout the section,
the dimension $N$ of $M$ satisfies $N \geq 2$.
First, varying the metric,
we show that for a generic metric
all nonconstant solutions are transversal,
in the sense of Definition~\ref{definition:transversal} below,
so that $\mathscr{S}$ is a one-dimensional manifold
(Proposition~\ref{proposition:generic-transversality}).
The structure of the branches then follows
from the classification of one-dimensional manifolds,
applied to the involution $u \mapsto -u$.
Finally, the parity of $k - j$ follows
from the constancy of $\sgn(\eps')\,(-1)^{\ind_\eps(u)}$ along the branches
(Proposition~\ref{proposition:sign-invariant}).

If $g$ is of class $C^r$ with $r \geq 2$ and $p > N$,
every solution $u \in W^{2,p}(M)$ of~\eqref{eq:AC}
belongs to $C^{2,\alpha}(M)$ by the Schauder estimates,
and $\ker L_{\eps, u}$ is a finite-dimensional subspace of $C^{2,\alpha}(M)$
that does not depend on whether $L_{\eps, u}$
acts on Sobolev or on H\"older spaces.
We need the following condition,
under which, by Lemma~\ref{lemma:transversal} below
and the implicit function theorem,
the solutions near $(u, \eps)$ form a curve.

\begin{definition}
	\label{definition:transversal}
	A solution $(u, \eps)$ of~\eqref{eq:AC} on $(M, g)$
	is \emph{transversal}
	if the only $\psi \in \ker L_{\eps, u}$
	such that $\int_M \psi\, \Delta_g u \dvol_g = 0$
	is $\psi = 0$.
\end{definition}

Nondegenerate solutions are transversal,
and a degenerate solution is transversal
if and only if $\ker L_{\eps, u}$ is spanned by a single function $\psi$
with $\int_M \psi\,\Delta_g u \dvol_g \neq 0$.

\begin{lemma}
	\label{lemma:transversal}
	Let $g$ be a metric of class $C^r$ with $r \geq 2$,
	let $p > N$,
	and let $(u, \eps)$ be a solution of~\eqref{eq:AC}.
	The following conditions are equivalent:
	\begin{enumerate}[label={\rm (\alph*)}]
		\item $(u, \eps)$ is transversal;
		\item the map $(v, \beta) \mapsto L_{\eps, u} v - 2\eps\beta\Delta_g u$
			is onto from $C^{2,\alpha}(M) \times \R$ to $C^{0,\alpha}(M)$;
		\item the same map is onto from $W^{2,p}(M) \times \R$ to $L^p(M)$.
	\end{enumerate}
	If these conditions hold,
	the kernel of the map in {\rm (b)} is one-dimensional.
\end{lemma}

\begin{proof}
	Let $(E, Y)$ be either $(C^{2,\alpha}(M), C^{0,\alpha}(M))$
	or $(W^{2,p}(M), L^p(M))$,
	and set $L \coloneqq L_{\eps, u}$ and $\mathcal{K} \coloneqq \ker L$.
	The operator $L \colon E \to Y$ is Fredholm of index zero
	and symmetric in $L^2(M)$,
	so by the Fredholm alternative
	$L(E) = \{f \in Y : \int_M f\psi \dvol_g = 0 \text{ for all } \psi \in \mathcal{K}\}$,
	which has codimension $\dim\mathcal{K}$ in $Y$.
	Since $\eps > 0$,
	the range of the map in~(b) or~(c) is $L(E) + \R\,\Delta_g u$.
	It equals $Y$ if and only if either $\mathcal{K} = \{0\}$,
	or $\dim\mathcal{K} = 1$ and $\Delta_g u \notin L(E)$,
	that is, $\int_M \psi\,\Delta_g u \dvol_g \neq 0$ for $\psi$ spanning $\mathcal{K}$.
	This is exactly transversality.
	The map in~(b) is Fredholm of index one,
	so it has a one-dimensional kernel when it is onto.
\end{proof}

\begin{proposition}
	\label{proposition:generic-transversality}
	There exists a residual subset $\mathscr{G}$
	of the space $\mathscr{M}^\infty$ of smooth Riemannian metrics on $M$,
	with the $C^\infty$ topology,
	such that for every $g \in \mathscr{G}$
	every nonconstant solution of~\eqref{eq:AC} on $(M, g)$
	is transversal.
\end{proposition}

The proof follows the transversality scheme
of~\cite{saut-temam79,uhlenbeck76}.
Its key step is the surjectivity of the differential
of~\eqref{eq:AC} with respect to $u$ and to the metric
at the nonconstant solutions.
An analogous computation, with conformal variations of the metric,
was carried out by Micheletti and Pistoia
for a related equation~\cite[Lemma~4.3]{micheletti-pistoia09}
(see also~\cite[Lemma~6.10]{andrade-conrado-nardulli-piccione-resende}
for systems).
For the reader's convenience we include the argument.
For a symmetric $2$-tensor $h$
we denote by $\dive_g h$ the $1$-form
$(\dive_g h)(Z) \coloneqq \sum_i (\nabla_{e_i} h)(e_i, Z)$,
where $(e_i)$ is a local orthonormal frame.
The first variation of the Laplacian is
\begin{equation}
	\label{eq:variation-laplacian}
	\frac{d}{dt}\Big|_{t=0} \Delta_{g + th} u
	=
	-\langle h, \nabla^2 u\rangle_g
	- \Bigl\langle \dive_g h - \frac{1}{2}\, d(\tr_g h),\, du \Bigr\rangle_g,
\end{equation}
which follows by differentiating
$\Delta_g u = g^{ij}(\partial_i\partial_j u - \Gamma_{ij}^l \partial_l u)$,
using
\[
\frac{d}{dt}g^{ij} = -h^{ij} \quad
{\rm and} \quad \frac{d}{dt}\Gamma_{ij}^l
= \frac{1}{2}g^{lm}(\nabla_i h_{jm} + \nabla_j h_{im} - \nabla_m h_{ij}).
\]

\begin{proof}[Proof of Proposition~\ref{proposition:generic-transversality}]
	Fix $p > N$ and an integer $r \geq 4$;
	Steps~1 and~2 below hold for every such $r$.
	Let $\mathscr{M}^r$ be the set of metrics of class $C^r$,
	which is an open subset of the separable Banach space $\mathcal{H}$
	of symmetric $2$-tensors of class $C^r$ on $M$,
	and set $X \coloneqq W^{2,p}(M)$, $Y \coloneqq L^p(M)$;
	as topological vector spaces,
	they do not depend on the metric of class $C^r$ used to define them.
	The set $U \subset X$ of nonconstant functions is open,
	and the map
	\[
		\Phi \colon U \times (0, +\infty) \times \mathscr{M}^r \to Y,
		\qquad
		\Phi(u, \eps, g) \coloneqq F_g(u, \eps),
	\]
	is of class $C^\infty$,
	since $X$ is a Banach algebra contained in $C^1(M)$
	and the coefficients of $\Delta_g$ in local coordinates
	are rational functions of $g$ and of its first derivatives.

	\emph{Step 1: $D\Phi$ is onto at every zero.}
	Let $(u, \eps, g)$ be a zero of $\Phi$,
	and set $L \coloneqq L_{\eps, u}$.
	The range of $D\Phi(u, \eps, g)$ contains $L(X)$,
	which is closed and of finite codimension,
	so it is closed.
	If it is not the whole of $Y$,
	by the Hahn--Banach theorem there is $\psi \in L^{p'}(M) \setminus \{0\}$
	such that $\int_M \psi f \dvol_g = 0$ for every $f$ in the range.
	The operator $L + 2$ is an isomorphism from $W^{2,q}(M)$ onto $L^q(M)$
	for every $q \in (1, \infty)$, since $3u^2 - 1 \geq-1$,
	and its inverse $R$ satisfies
	$\int_M (Rf_1) f_2 \dvol_g = \int_M f_1 (Rf_2) \dvol_g$
	for $f_1 \in L^{p'}(M)$ and $f_2 \in L^p(M)$,
	by density of smooth functions.
	For $f \in Y$, the function $v \coloneqq Rf$ satisfies $Lv = f - 2Rf$,
	so $0 = \int_M \psi\, Lv \dvol_g = \int_M (\psi - 2R\psi) f \dvol_g$.
	Hence $\psi = 2R\psi$,
	and a bootstrap gives $\psi \in W^{2,q}(M)$ for every $q < \infty$;
	then $L\psi = 0$, and $\psi \in C^{2,\alpha}(M)$ by the Schauder estimates.
	Moreover, $\int_M \psi\, \partial_g\Phi(u, \eps, g)[h] \dvol_g = 0$
	for every $h \in \mathcal{H}$,
	where $\partial_g\Phi(u, \eps, g)[h]$
	is $-\eps^2$ times the left-hand side of~\eqref{eq:variation-laplacian}.
	Since $h$ is symmetric and $\tr_g h = \langle h, g\rangle_g$,
	integrations by parts give
	\begin{align*}
		\int_M \psi\,\langle \dive_g h, du\rangle_g \dvol_g
		&=
		-\int_M \langle h, d\psi\otimes du\rangle_g \dvol_g
		- \int_M \psi\,\langle h, \nabla^2 u\rangle_g \dvol_g,
		\\
		\int_M \psi\,\langle d(\tr_g h), du\rangle_g \dvol_g
		&=
		-\int_M \langle h, g\rangle_g
		\bigl(\langle d\psi, du\rangle_g + \psi\,\Delta_g u\bigr) \dvol_g,
	\end{align*}
	so that the terms containing $\nabla^2 u$ cancel,
	and by~\eqref{eq:variation-laplacian} we obtain
	$\int_M \langle h, T\rangle_g \dvol_g = 0$ for every $h$, where
	\[
		T
		\coloneqq
		\frac{1}{2}(d\psi \otimes du + du \otimes d\psi)
		- \frac{1}{2}\bigl(\langle d\psi, du\rangle_g + \psi\,\Delta_g u\bigr) g.
	\]
	The tensor $T$ is continuous,
	because $\psi, u \in C^1(M)$ and $\Delta_g u = \eps^{-2}W'(u)$,
	hence $T \equiv 0$.

	The open set $\Omega \coloneqq \{du \neq 0\}$ is nonempty,
	because $u$ is not constant.
	At a point of $\Omega$,
	since $N \geq 2$ there is $v \neq 0$ with $du(v) = 0$,
	and $T(v, v) = 0$ gives $\langle d\psi, du\rangle_g + \psi\,\Delta_g u = 0$.
	Then $d\psi\otimes du + du\otimes d\psi = 0$ with $du \neq 0$:
	evaluating on $(du^\sharp, du^\sharp)$ gives $d\psi(du^\sharp) = 0$,
	and then evaluating on $(w, du^\sharp)$ gives $d\psi(w)\,|du|^2 = 0$ for every $w$.
	Hence $d\psi = 0$, and therefore $\psi\,\Delta_g u = 0$.
	On a connected component $\Omega_0$ of $\Omega$,
	$\psi$ is then a constant $c_0$.
	If $c_0 \neq 0$, then $u^3 - u = \eps^2\Delta_g u = 0$ on $\Omega_0$,
	so $u$ takes values in $\{0, \pm 1\}$ on the connected set $\Omega_0$
	and is constant there,
	which contradicts $du \neq 0$.
	Hence $\psi$ vanishes on $\Omega_0$.
	The metric $g$ is of class $C^r \subset C^{0,1}$,
	and $L\psi = 0$ reads $\Delta_g\psi = \eps^{-2}(3u^2 - 1)\psi$,
	with a bounded coefficient,
	so by the unique continuation theorem
	of Aronszajn, Krzywicki and Szarski~\cite[Section~5, Remark~3]{aronszajn-krzywicki-szarski62}
	a solution of $L\psi = 0$ that vanishes
	on a nonempty open subset of a coordinate ball
	vanishes on the whole ball.
	Hence the set of points near which $\psi$ vanishes
	is open, closed and nonempty,
	and since $M$ is connected, $\psi \equiv 0$, a contradiction.

	\emph{Step 2: the transversal metrics of class $C^r$ form a residual set.}
	Let $z = (u, \eps, g)$ be a zero of $\Phi$,
	and set $A \coloneqq D_{(u,\eps)}\Phi(z)$ and $B \coloneqq D_g\Phi(z)$.
	The operator $A$ is Fredholm of index one.
	Since $A$ has closed range of finite codimension and $D\Phi(z)$ is onto,
	there is a finite-dimensional $\mathcal{F} \subset \mathcal{H}$
	with $B(\mathcal{F}) + A(X \times \R) = Y$;
	the restriction of $D\Phi(z)$ to $X \times \R \times \mathcal{F}$
	is Fredholm and onto,
	so it is an isomorphism from a closed complement $\mathcal{W}$ of its kernel onto $Y$,
	and $\mathcal{W}$ is a closed complement of $\ker D\Phi(z)$.
	By the implicit function theorem,
	$\mathscr{Z} \coloneqq \Phi^{-1}(0)$ is a separable $C^\infty$ Banach manifold.
	The kernel of the differential at $z$ of the projection $\pi \colon \mathscr{Z} \to \mathscr{M}^r$
	is $\ker A \times \{0\}$,
	and its range is $\{h : Bh \in A(X\times\R)\}$,
	whose codimension equals that of $A(X \times \R)$,
	since $h \mapsto Bh + A(X\times\R)$ is onto $Y / A(X\times\R)$.
	Hence $d\pi(z)$ is Fredholm of index one,
	and it is onto if and only if $A$ is onto.
	Since $\pi$ is of class $C^\infty$ and its index is one,
	the Sard--Smale theorem~\cite{smale65}
	shows that the set $\mathscr{R}^r$ of regular values of $\pi$
	is residual in $\mathscr{M}^r$,
	and by Lemma~\ref{lemma:transversal}(c)
	a metric belongs to $\mathscr{R}^r$
	if and only if all its nonconstant solutions are transversal.

	\emph{Step 3: smooth metrics.}
	For $n \geq 1$, let $\mathscr{P}_n^r \subset \mathscr{M}^r$
	be the set of metrics for which every solution $(u, \eps)$
	with $\eps \geq 1/n$ and $\osc u \coloneqq \max u - \min u \geq 1/n$
	is transversal.
	It contains $\mathscr{R}^r$, so it is dense.
	It is also open:
	we show that its complement is closed.
	Let $g_i \notin \mathscr{P}_n^r$ converge to $g$ in $\mathscr{M}^r$,
	and let $(u_i, \sigma_i)$ be non-transversal solutions on $(M, g_i)$
	with $\sigma_i \geq 1/n$ and $\osc u_i \geq 1/n$.
	By the first assertion of Proposition~\ref{proposition:compactness}
	and by Theorem~\ref{theorem:global}(a),
	whose proofs use only the maximum principle,
	an integration by parts and the Poincar\'e inequality,
	and hence hold for metrics of class $C^2$,
	one has $|u_i| \leq 1$ and $\sigma_i < \lambda_1(g_i)^{-1/2}$,
	which is bounded since $\lambda_1(g_i) \to \lambda_1(g) > 0$
	by the min-max characterization.
	The constants in the elliptic estimates for $\Delta_{g_i}$
	are uniform in $i$,
	so, as in the proof of Proposition~\ref{proposition:compactness},
	$(u_i)$ is bounded in $W^{2,q}(M)$ for every $q < \infty$,
	hence in $C^{1,\alpha}(M)$, and then in $W^{3,p}(M)$.
	Up to a subsequence, $(u_i, \sigma_i) \to (u, \sigma)$ in $X \times \R$,
	where $(u, \sigma)$ is a solution on $(M, g)$
	with $\sigma \geq 1/n$ and $\osc u \geq 1/n$.
	If $g \in \mathscr{P}_n^r$,
	then $D_{(u,\eps)}\Phi(u, \sigma, g)$ is onto
	by Lemma~\ref{lemma:transversal}(c),
	and since the surjective operators form an open set,
	so is $D_{(u,\eps)}\Phi(u_i, \sigma_i, g_i)$ for $i$ large,
	which contradicts Lemma~\ref{lemma:transversal}(c).
	Hence $g \notin \mathscr{P}_n^r$.
	For a smooth metric, membership in $\mathscr{P}_n^r$ does not depend on $r$,
	and we set $\mathscr{P}_n \coloneqq \mathscr{P}_n^r \cap \mathscr{M}^\infty$.
	It is open in $\mathscr{M}^\infty$,
	since the $C^\infty$ topology is finer than the $C^r$ topology,
	and it is dense.
	Indeed, given $g \in \mathscr{M}^\infty$, $\ell \geq r$ and $\eta > 0$,
	there is $g' \in \mathscr{P}_n^\ell$ with $\|g' - g\|_{C^\ell} < \eta/2$,
	and since $\mathscr{P}_n^\ell$ is open
	and smooth metrics are dense in $\mathscr{M}^\ell$,
	there is a smooth $g'' \in \mathscr{P}_n^\ell$ with $\|g'' - g'\|_{C^\ell} < \eta/2$.
	Then $g'' \in \mathscr{P}_n$ and $\|g'' - g\|_{C^\ell} < \eta$,
	and $\ell$ and $\eta$ are arbitrary.
	Hence $\mathscr{G} \coloneqq \bigcap_n \mathscr{P}_n$ is residual,
	and it has the required property,
	since every nonconstant solution satisfies $\eps \geq 1/n$ and $\osc u \geq 1/n$
	for $n$ large.
\end{proof}

\begin{proposition}
	\label{proposition:sign-invariant}
	Let $g$ be a smooth metric,
	let $I$ be an open interval,
	and let $c \colon I \to C^{2,\alpha}(M) \times (0, +\infty)$,
	$c(\tau) = (u(\tau), \eps(\tau))$,
	be a smooth embedding
	whose image consists of transversal nonconstant solutions of~\eqref{eq:AC},
	and such that the function $\tau \mapsto \eps(\tau)$ is not constant.
	Then:
	\begin{enumerate}[label={\rm (\alph*)}]
		\item $\eps'(\tau) = 0$ if and only if $u(\tau)$ is degenerate,
			and the set $D$ of such $\tau$ is discrete in $I$;
		\item the function
			\[
				\chi(\tau)
				\coloneqq
				\sgn\bigl(\eps'(\tau)\bigr)\,
				(-1)^{\ind_{\eps(\tau)}(u(\tau))},
				\qquad \tau \in I \setminus D,
			\]
			is constant on $I \setminus D$.
	\end{enumerate}
\end{proposition}

\begin{proof}
	Write $L_\tau \coloneqq L_{\eps(\tau), u(\tau)}$.
	Differentiating $F_g(u(\tau), \eps(\tau)) = 0$ gives
	\begin{equation}
		\label{eq:tangent}
		L_\tau u'(\tau) = 2\eps(\tau)\eps'(\tau)\,\Delta_g u(\tau).
	\end{equation}

	Since $c$ is an embedding, $c' \neq 0$.
	For every $\tau_0 \in I$,
	the operators
    \[
    L_\tau - L_{\tau_0}
	= -(\eps(\tau)^2 - \eps(\tau_0)^2)\Delta_g + 3(u(\tau)^2 - u(\tau_0)^2)
    \]
	are small relative to $L_{\tau_0}$ as $\tau \to \tau_0$,
	since $\|\Delta_g v\|_{L^2} \leq\eps(\tau_0)^{-2}(\|L_{\tau_0}v\|_{L^2} + 2\|v\|_{L^2})$
	for $v \in H^2(M)$
	and $u(\tau) \to u(\tau_0)$ in $C^0(M)$;
	hence $L_\tau \to L_{\tau_0}$ in the generalized sense~\cite[Theorem~IV.2.24]{kato95}.

	(a) If $\eps'(\tau) = 0$,
	then $u'(\tau) \neq 0$ because $c' \neq 0$,
	and by~\eqref{eq:tangent} $u'(\tau) \in \ker L_\tau$,
	so $u(\tau)$ is degenerate.
	Conversely, if $u(\tau)$ is degenerate,
	by transversality $\ker L_\tau$ is spanned by some $\psi$
	with $\int_M \psi\,\Delta_g u(\tau) \dvol_g \neq 0$;
	multiplying~\eqref{eq:tangent} by $\psi$ and integrating,
	the left-hand side vanishes by the symmetry of $L_\tau$,
	hence $\eps'(\tau) = 0$.
	By Lemma~\ref{lemma:transversal}
	and the real-analytic implicit function theorem
	(see, e.g.,~\cite[Section~I.5]{kielhoefer12}),
	the set $\mathscr{Z}$ of transversal nonconstant solutions
	is an embedded real-analytic submanifold of dimension one
	of $C^{2,\alpha}(M) \times (0, +\infty)$,
	since transversality is an open condition.
	By invariance of domain,
	$c(I)$ is a connected open subset of $\mathscr{Z}$,
	on which $\eps$ is real-analytic.
	Since $c' \neq 0$ and $\mathscr{Z}$ is one-dimensional,
	$\eps'(\tau) = 0$ if and only if the differential of $\eps$ vanishes at $c(\tau)$.
	If these critical points had an accumulation point in $c(I)$,
	then by the identity theorem, applied chart by chart,
	$\eps$ would be constant on $c(I)$,
	contrary to the assumption.
	Hence $D$ is discrete.

	(b) On each connected component of $I \setminus D$,
	the solutions are nondegenerate,
	so by the continuity of the spectrum
	no eigenvalue of $L_\tau$ crosses $0$
	and the Morse index is constant,
	while $\eps'$ has constant sign;
	thus $\chi$ is locally constant on $I \setminus D$.
	Let $\tau_0 \in D$.
	By~(a) and transversality,
	$0$ is a simple eigenvalue of the self-adjoint operator $L_{\tau_0}$ in $L^2(M)$,
	with eigenfunction $\psi_0$ such that $\int_M \psi_0\,\Delta_g u(\tau_0) \dvol_g \neq 0$,
	and $u'(\tau_0) \in \ker L_{\tau_0} \setminus \{0\}$,
	so that $\int_M \psi_0 u'(\tau_0) \dvol_g \neq 0$.
	Choose $\rho > 0$ with $\mathrm{spec}(L_{\tau_0}) \cap [-2\rho, 2\rho] = \{0\}$.
	By the continuity of a finite system of eigenvalues~\cite[Theorem~IV.3.16 and Section~IV.3.5]{kato95},
	there is a neighbourhood $I_0$ of $\tau_0$ such that,
	for $\tau \in I_0$,
	the spectrum of $L_\tau$ in $(-2\rho, 2\rho)$
	consists of one simple eigenvalue $\nu(\tau)$ with $|\nu(\tau)| < \rho$,
	whose spectral projection $P(\tau)$ is continuous in $\tau$.
	The function $\psi_\tau \coloneqq P(\tau)\psi_0$ is an eigenfunction for $\nu(\tau)$,
	continuous in $\tau$ in $L^2(M)$,
	and $\psi_{\tau_0} = \psi_0$, so $\psi_\tau \neq 0$.
	Since $L_\tau \geq-1$,
	the eigenvalues of $L_\tau$ in $(-\infty, -\rho]$ lie in $[-1, -2\rho]$,
	and their number $N_-$, counted with multiplicity,
	is the rank of the spectral projection of $L_\tau$
	associated with a contour through $-2$ and $-3\rho/2$,
	which does not meet the spectrum of $L_\tau$ for $\tau \in I_0$;
	hence $N_-$ does not depend on $\tau \in I_0$.
	Therefore $\ind_{\eps(\tau)}(u(\tau))$ equals $N_- + 1$ if $\nu(\tau) < 0$
	and $N_-$ if $\nu(\tau) > 0$.
	Multiplying~\eqref{eq:tangent} by $\psi_\tau$ and integrating,
	\[
		\nu(\tau)\int_M \psi_\tau u'(\tau) \dvol_g
		=
		2\eps(\tau)\eps'(\tau)\int_M \psi_\tau\,\Delta_g u(\tau) \dvol_g.
	\]
	After shrinking $I_0$,
	both integrals are nonzero with constant sign,
	so $\sgn\nu(\tau) = \kappa\,\sgn\eps'(\tau)$ for a constant $\kappa \in \{\pm 1\}$.
	For $\tau \in I_0 \setminus D$,
	one has $\nu(\tau) \neq 0$
	and $\sgn(\nu(\tau))\,(-1)^{\ind_{\eps(\tau)}(u(\tau))} = (-1)^{N_-}$,
	hence $\chi(\tau) = \kappa(-1)^{N_-}$ on $I_0 \setminus D$.
	Since $D$ is discrete and $I$ is connected,
	$\chi$ is constant on $I \setminus D$.
\end{proof}

Let $\mathscr{G}_{\mathrm{s}}$ be the set of metrics in $\mathscr{G}$
with simple spectrum;
it is residual, as the intersection of two residual sets,
since the metrics with simple spectrum form a residual set
in the $C^\infty$ topology,
by the results of Albert~\cite[Theorems~1 and~2]{albert75}
and Uhlenbeck~\cite[Theorem~8]{uhlenbeck76},
and we prove that it has the properties stated in Theorem~\ref{theorem:generic}.
For $g \in \mathscr{G}_{\mathrm{s}}$,
let $\mathscr{B} \coloneqq \{(0, \eps_j) : j \geq 1\}$,
let $\iota(u, \eps) \coloneqq (-u, \eps)$,
and let $s \mapsto \gamma_j(s) = (u^{(j)}(s), \eps^{(j)}(s))$, $|s| < \delta_j$,
be the local curve at $(0, \eps_j)$ given by Theorem~\ref{theorem:local}(a),
where $u^{(j)}$ and $\eps^{(j)}$ denote the functions
$u(s)$ and $\eps(s)$ of that theorem with $k = j$.

\begin{proof}[Proof of Theorem~\ref{theorem:generic}]
	(a) By Theorem~\ref{theorem:global}(b),
	$\mathscr{S} \setminus \mathscr{B}$ is the set of nonconstant solutions,
	and $\mathscr{B}$ is closed and discrete in $C^{2,\alpha}(M) \times (0, +\infty)$,
	because $\eps_j \to 0$.
	The map $F_g \colon C^{2,\alpha}(M) \times (0,+\infty) \to C^{0,\alpha}(M)$
	is real-analytic,
	and at every point of $\mathscr{S} \setminus \mathscr{B}$
	its differential is onto with a one-dimensional kernel,
	by Proposition~\ref{proposition:generic-transversality}
	and Lemma~\ref{lemma:transversal}.
	Since being nonconstant is an open condition,
	the real-analytic implicit function theorem
	(see, e.g.,~\cite[Section~I.5]{kielhoefer12})
	shows that $\mathscr{S} \setminus \mathscr{B}$
	is an embedded real-analytic submanifold of dimension one.
	Near $(0, \eps_j)$,
	since $\int_M u^{(j)}(s)\varphi_j \dvol_g = s\|\varphi_j\|_{L^2}^2$,
	the curve $\gamma_j$ is injective, with continuous inverse
	\[
		(u, \eps) \mapsto \frac{\int_M u\varphi_j \dvol_g}{\|\varphi_j\|_{L^2}^2},
	\]
	and $u^{(j)}(s)$ is nonconstant for $s \neq 0$ by Theorem~\ref{theorem:local}(a).
	Let $V$ be the neighbourhood $V_j$ given by Theorem~\ref{theorem:local}(a);
	shrinking it, we may assume that it contains no other point of $\mathscr{B}$,
	since the values $\eps_i$ are distinct and accumulate only at $0$.
	Choose $\delta \in (0, \delta_j)$ with $\gamma_j([-\delta, \delta]) \subset V$,
	and let
	\[
		V_j'
		\coloneqq
		\Bigl\{
			(u, \eps) \in V :
			\Bigl|\int_M u\varphi_j \dvol_g\Bigr| < \delta\|\varphi_j\|_{L^2}^2
		\Bigr\}.
	\]
	Then $V_j'$ is a neighbourhood of $(0, \eps_j)$
	with $\mathscr{S} \cap V_j' = \gamma_j((-\delta, \delta))$,
	and $\gamma_j$ is real-analytic with $\gamma_j'(0) = (\varphi_j, 0) \neq 0$.
	Hence $\mathscr{S}$ is an embedded real-analytic submanifold of dimension one.
	It is $\sigma$-compact,
	since $\mathscr{S} = \bigcup_n \mathscr{S}_{[1/n, \eps_1]}$
	and these sets are compact by Proposition~\ref{proposition:compactness},
	hence second countable.
	The last assertion follows from the classification
	of connected one-dimensional manifolds~\cite[Appendix]{milnor65}
	(see also~\cite{gale87});
	the proof in~\cite{milnor65} is written for submanifolds of $\R^d$,
	but it uses only a Riemannian metric to parametrize by arc length.

	(b) The map $\iota$ is a diffeomorphism of $\mathscr{S}$,
	because $W'$ is odd,
	and its fixed points in $\mathscr{S}$ are the points of $\mathscr{B}$.
	Since $\mathscr{C}_k$ is connected and contains the fixed point $(0, \eps_k)$,
	one has $\iota(\mathscr{C}_k) = \mathscr{C}_k$,
	and by Theorem~\ref{theorem:local}(a)
	$\iota(\gamma_k(s)) = \gamma_k(-s)$,
	so $\iota$ exchanges the two sides of $(0, \eps_k)$ in $\mathscr{C}_k$.

	If $\mathscr{C}_k$ is diffeomorphic to $\R$,
	then $\iota$ is a homeomorphism of $\R$
	that reverses the orientation near a fixed point,
	hence it is strictly decreasing,
	and since $x \mapsto \iota(x) - x$ is strictly decreasing
	from $+\infty$ to $-\infty$,
	$\iota$ has exactly one fixed point.
	Thus $\mathscr{C}_k \cap \mathscr{B} = \{(0, \eps_k)\}$.
	For $a \in (0, \eps_1)$,
	the set $\mathscr{C}_k \cap \mathscr{S}_{[a, \eps_1]}$ is compact,
	so its preimage under a homeomorphism $h \colon \R \to \mathscr{C}_k$ is bounded,
	and the $\eps$-component of $h(x)$ is smaller than $a$ for $|x|$ large.

	If $\mathscr{C}_k$ is diffeomorphic to a circle,
	then $J \coloneqq \mathscr{C}_k \setminus \{(0, \eps_k)\}$
	is diffeomorphic to an open interval,
	whose ends correspond to $s \to 0^+$ and $s \to 0^-$ along $\gamma_k$.
	The map $\iota$ preserves $J$ and exchanges its ends,
	so it is a decreasing homeomorphism of an interval,
	and it has exactly one fixed point in $J$.
	Hence $\mathscr{C}_k \cap \mathscr{B}$ consists of $(0, \eps_k)$
	and of exactly one other point $(0, \eps_j)$.
	Finally, $\mathscr{C}_k$ is compact and $\eps$ is positive and continuous on it,
	so $\eps$ is bounded away from $0$ on $\mathscr{C}_k$.

	In case~(i), condition~(i) of Theorem~\ref{theorem:global}(b) holds
	and condition~(ii) fails;
	in case~(ii), the opposite occurs.

	Finally, we prove that $k - j$ is odd in case~(ii).
	Assume that $\mathscr{C}_k$ contains $(0, \eps_j)$ with $j \neq k$.
	Then $\mathscr{C}_k$ is a circle,
	and $\mathscr{C}_k \setminus \{(0, \eps_k), (0, \eps_j)\}$
	consists of two arcs contained in $\mathscr{S} \setminus \mathscr{B}$.
	Let $c \colon (0,1) \to \mathscr{S} \setminus \mathscr{B}$
	be a smooth embedding onto one of them,
	$c(\tau) = (u(\tau), \eps(\tau))$,
	with $c(\tau) \to (0, \eps_k)$ as $\tau \to 0$
	and $c(\tau) \to (0, \eps_j)$ as $\tau \to 1$.
	For $\tau$ close to $0$,
	$c(\tau)$ lies in the neighbourhood $V_k'$ of part~(a),
	so $c(\tau) = \gamma_k(s(\tau))$,
	where $s(\tau) = \int_M u(\tau)\varphi_k \dvol_g / \|\varphi_k\|_{L^2}^2$
	is smooth, with $s' \neq 0$ and $|s(\tau)|$ increasing.
	By Theorem~\ref{theorem:local},
	$(\eps^{(k)})'(s) = (\eps^{(k)})''(0)s + O(s^3)$
	with $(\eps^{(k)})''(0) < 0$,
	so $(\eps^{(k)})'(s)$ has the sign of $-s$ for $s \neq 0$ small,
	so $\eps'(\tau) = (\eps^{(k)})'(s(\tau))\, s'(\tau) < 0$,
	and the Morse index of $u(\tau)$ is $k$.
	Hence $\tau \mapsto \eps(\tau)$ is not constant,
	and $\chi(\tau) = -(-1)^k$ for $\tau$ close to $0$.
	In the same way,
	for $\tau$ close to $1$ one has $c(\tau) = \gamma_j(s(\tau))$ with $|s(\tau)|$ decreasing,
	so $\eps'(\tau) > 0$, the Morse index is $j$,
	and $\chi(\tau) = (-1)^j$.
	By Proposition~\ref{proposition:sign-invariant},
	$-(-1)^k = (-1)^j$, that is, $k - j$ is odd.
\end{proof}

\begin{remark}
	\label{remark:dancer}
	A weaker form of the parity in Theorem~\ref{theorem:generic}(b)(ii)
	holds for every metric with simple spectrum.
	Let $g$ have simple spectrum, let $k \geq 1$,
	and assume that $\eps$ is bounded away from $0$ on $\mathscr{C}_k$,
	that is, condition~(i) of Theorem~\ref{theorem:global}(b) fails.
	Then $\mathscr{C}_k$ is compact by Proposition~\ref{proposition:compactness},
	so it contains finitely many bifurcation points $(0, \eps_j)$,
	and those with $j$ even are as many as those with $j$ odd.
	This follows from a refinement of Rabinowitz's theorem
	due to Dancer~\cite[Theorem~1]{dancer74},
	since, in the formulation~\eqref{eq:fixed-point},
	the Leray--Schauder index of the trivial solution
	jumps by $2(-1)^{j+1}$ at $\mu_j$.
	In particular, if $\mathscr{C}_k$ contains exactly two bifurcation points
	$(0, \eps_k)$ and $(0, \eps_j)$,
	then $k - j$ is odd.
	The proof of the parity in Theorem~\ref{theorem:generic}
	is a local version, along the branch, of this degree argument.
\end{remark}

\section{Reconnection near a double eigenvalue}%
\label{sec:reconnection}

This section is devoted to the proof of Theorem~\ref{theorem:reconnection}.
We first prove the following version of it along a family of metrics,
which is the core of the argument.

\begin{proposition}
	\label{proposition:family}
	Let $M$ be a closed connected manifold of dimension $N \geq 2$,
	let $k \geq 1$,
	and let $(g_t)_{t \in [0, t_0)}$ be a family of Riemannian metrics on $M$
	that is continuous in the $C^\infty$ topology.
	Assume that:
	\begin{enumerate}[label={\rm (\alph*)}]
		\item $\lambda_k(g_0) = \lambda_{k+1}(g_0)$
			is an eigenvalue of $-\Delta_{g_0}$ of multiplicity exactly two;
		\item for every $t \in (0, t_0)$
			one has $\lambda_k(g_t) < \lambda_{k+1}(g_t)$,
			and there exist eigenfunctions $\varphi_k^t$ and $\varphi_{k+1}^t$
			of $-\Delta_{g_t}$ associated with these eigenvalues,
			with unit norm in $L^2(M, g_t)$,
			such that $\varphi_k^t \to \varphi_a$
			and $\varphi_{k+1}^t \to \varphi_b$ in $L^2(M)$
			as $t \to 0^+$;
		\item the function $p$ defined by~\eqref{eq:p-theta}
			with these $\varphi_a$ and $\varphi_b$
			satisfies $p'(\theta) < 0$ for every $\theta \in [0, \pi/2]$.
	\end{enumerate}
	Then there exist $t_1 \in (0, t_0)$ and $C > 0$ such that,
	for every $t \in (0, t_1)$,
	setting
    \[
    d_t \coloneqq \frac{\lambda_{k+1}(g_t) - \lambda_k(g_t)}{\lambda_k(g_t)},
    \]
	the following holds for the equation~\eqref{eq:AC} on $(M, g_t)$:
	\begin{enumerate}[label={\rm (\roman*)}]
		\item The points $(0, \eps_k(g_t))$ and $(0, \eps_{k+1}(g_t))$
			belong to $\mathscr{S}$,
			and $\mathscr{C}_k = \mathscr{C}_{k+1}$.
			This connected component of $\mathscr{S}$ is compact,
			it is a real-analytic embedded closed curve
			in $C^{2,\alpha}(M) \times (0, +\infty)$,
			and every $(u, \eps)$ in it satisfies
			\[
				\|u\|_{C^{2,\alpha}} \leq C\sqrt{d_t},
				\qquad
				(1 + C d_t)^{-1/2}\,\eps_k(g_t) \leq \eps \leq \eps_k(g_t).
			\]
		\item Every point of $\mathscr{C}_k$
			other than $(0, \eps_k(g_t))$ and $(0, \eps_{k+1}(g_t))$
			is a transversal nonconstant solution,
			and the minimum of $\eps$ on $\mathscr{C}_k$
			is smaller than $\eps_{k+1}(g_t)$.
		\item Assume, in addition, that the function
			\begin{equation}
				\label{eq:m-theta}
				m(\theta) \coloneqq \sin^2\theta - \frac{2p(\theta)\sin 2\theta}{p'(\theta)},
				\qquad \theta \in [0, \pi/2],
			\end{equation}
			has exactly one critical point in $(0, \pi/2)$,
			and that it is nondegenerate.
			Then, after decreasing $t_1$,
			$\mathscr{C}_k$ contains exactly two degenerate solutions,
			$(u_t^*, \eps_t^*)$ and $(-u_t^*, \eps_t^*)$,
			which are nondegenerate critical points of $\eps$ along $\mathscr{C}_k$;
			on each of the two arcs of $\mathscr{C}_k$
			from $(0, \eps_k(g_t))$ to $(0, \eps_{k+1}(g_t))$,
			the Morse index of the solutions is $k$
			before the degenerate solution
			and $k + 1$ after it.
	\end{enumerate}
\end{proposition}

To prove Proposition~\ref{proposition:family},
we perform a Lyapunov--Schmidt reduction
onto the plane spanned by $\varphi_k^t$ and $\varphi_{k+1}^t$
(Lemma~\ref{lemma:reduction}),
we rescale the reduced equation by the spectral gap
(Lemma~\ref{lemma:rescaling}),
we compute explicitly the zeros of the limiting system,
in polar coordinates including the bifurcation points
(Lemma~\ref{lemma:limiting-system}),
and we show that the closed curve of zeros joining the two bifurcation points
persists for $t$ small, together with its local uniqueness
(Lemma~\ref{lemma:persistence}).
In Section~\ref{subsec:g0} we show that the hypotheses of
Proposition~\ref{proposition:family} depend only on $g_0$
and on the direction of approach,
and we deduce Theorem~\ref{theorem:reconnection}.
Until Section~\ref{subsec:g0},
we work under the hypotheses of Proposition~\ref{proposition:family},
and we use the parameter $\lambda = \eps^{-2}$,
so that the equation on $(M, g_t)$ reads
\begin{equation}
	\label{eq:AC-lambda-t}
	-\Delta_{g_t} u = \lambda(u - u^3)
	\quad \text{on } M.
\end{equation}
For $t \in (0, t_0)$ we write
\[
	\lambda_a^t \coloneqq \lambda_k(g_t),
	\quad
	\lambda_b^t \coloneqq \lambda_{k+1}(g_t),
	\quad
	\varphi_a^t \coloneqq \varphi_k^t,
	\quad
	\varphi_b^t \coloneqq \varphi_{k+1}^t,
	\quad
	d_t \coloneqq \frac{\lambda_b^t - \lambda_a^t}{\lambda_a^t} > 0,
\]
and we denote by $\Lambda > 0$ the double eigenvalue $\lambda_k(g_0) = \lambda_{k+1}(g_0)$.
By the continuity of the eigenvalues with respect to the metric,
$\lambda_a^t \to \Lambda$, $\lambda_b^t \to \Lambda$ and $d_t \to 0$ as $t \to 0^+$,
and passing to the limit in the eigenvalue equations,
$\varphi_a$ and $\varphi_b$ form an orthonormal basis in $L^2(M, g_0)$
of the eigenspace of $-\Delta_{g_0}$ associated with $\Lambda$.
The convergence in hypothesis~(b) of Proposition~\ref{proposition:family}
holds in $C^{2,\alpha}(M)$:
by the $L^p$ estimates and a Sobolev bootstrap, followed by the Schauder estimates,
with constants depending on bounds for $g_t$ in $C^{1,\beta}$
and therefore uniform in $t$,
the functions $\varphi_a^t$ and $\varphi_b^t$ are bounded in $C^{2,\beta}(M)$
for a fixed $\beta \in (\alpha, 1)$,
so every sequence $t_i \to 0^+$ has a subsequence
along which they converge in $C^{2,\alpha}(M)$,
and the limits are $\varphi_a$ and $\varphi_b$
by the convergence in $L^2(M)$.
We set $E_t \coloneqq \mathrm{span}\{\varphi_a^t, \varphi_b^t\}$,
and we denote by $P_t$ the orthogonal projection of $L^2(M, g_t)$ onto $E_t$
and by $E_t^\perp$ the orthogonal complement of $E_t$ in $L^2(M, g_t)$.

The proofs of Lemmas~\ref{lemma:reduction}--\ref{lemma:persistence}
and of Proposition~\ref{proposition:family} below
use the family $(g_t)$ only through the convergence,
as $t \to 0^+$,
of $g_t$ to $g_0$ in the $C^3$ topology,
of $\lambda_a^t$ and $\lambda_b^t$ to $\Lambda$,
and of $\varphi_a^t$ and $\varphi_b^t$ to $\varphi_a$ and $\varphi_b$ in $L^2(M)$;
in the proof of Lemma~\ref{lemma:reduction},
the implicit function theorem is applied with parameters in a compact set
containing the limit metric $g_0$,
on which $g \mapsto \Delta_g$ and $g \mapsto P_g$ are continuous.
Hence they apply verbatim to a sequence of smooth metrics $g_i$,
with the compact set $\{g_0\} \cup \{g_i : i \geq i_0\}$ in place of $\{g_t : t \in [0, t_1/2]\}$
and with $t \to 0^+$ replaced by $i \to \infty$,
such that $g_i \to g_0$ in the $C^3$ topology,
$\lambda_k(g_i) < \lambda_{k+1}(g_i)$,
and suitable $L^2(M, g_i)$-normalized eigenfunctions
associated with $\lambda_k(g_i)$ and $\lambda_{k+1}(g_i)$
converge to $\varphi_a$ and $\varphi_b$ in $L^2(M)$.
We will use this remark in the proof of Theorem~\ref{theorem:reconnection}.

\begin{lemma}[Lyapunov--Schmidt reduction]
	\label{lemma:reduction}
	There exist $\rho > 0$, $t_1 \in (0, t_0)$
	and an open interval $I$ containing $\Lambda$
	such that the following holds for every $t \in (0, t_1)$.
	For every $\lambda \in I$
	and every $v = x\varphi_a^t + y\varphi_b^t \in E_t$ with $x^2 + y^2 < \rho^2$,
	there exists a unique small
	$w = w_t(x, y, \lambda) \in E_t^\perp \cap C^{2,\alpha}(M)$
	such that
	\[
		(\mathrm{Id} - P_t)
		\bigl[
			-\Delta_{g_t}(v + w) - \lambda(v + w) + \lambda(v + w)^3
		\bigr]
		= 0.
	\]
	The map $w_t$ is smooth, odd in $(x, y)$,
	and vanishes to third order at $(x, y) = 0$,
	with bounds on its derivatives of any order that are uniform in $t \in (0, t_1)$.
	Moreover, $u = v + w_t(x, y, \lambda)$ solves~\eqref{eq:AC-lambda-t}
	if and only if $\mathscr{R}_t(x, y, \lambda) = 0$, where
	\[
		\mathscr{R}_t(x, y, \lambda)
		\coloneqq
		\Bigl(
			(\lambda - \lambda_a^t)x - \lambda\int_M (v + w_t)^3\varphi_a^t \dvol_{g_t},
			\;
			(\lambda - \lambda_b^t)y - \lambda\int_M (v + w_t)^3\varphi_b^t \dvol_{g_t}
		\Bigr),
	\]
	and every solution $(u, \lambda)$ of~\eqref{eq:AC-lambda-t}
	close to $(0, \Lambda)$ in $C^{2,\alpha}(M) \times \R$
	is of this form.
\end{lemma}

\begin{proof}
	The difficulty is that the spaces $E_t$ and $E_t^\perp$,
	and the inner product of $L^2(M, g_t)$,
	depend on $t$;
	we reduce to fixed spaces and apply the implicit function theorem
	with $t$ as a parameter, including $t = 0$.
	The spaces $C^{2,\alpha}(M)$ and $C^{0,\alpha}(M)$
	do not depend on the metric,
	and since $g_t \to g_0$ in the $C^3$ topology,
	the map $t \mapsto \Delta_{g_t}$ is continuous on $[0, t_0)$
	in the norm of bounded operators from $C^{2,\alpha}(M)$ to $C^{0,\alpha}(M)$.

	By hypothesis~(a) and the continuity of the eigenvalues,
	there exist $t_1 > 0$, an open interval $I \ni \Lambda$ with compact closure,
	and $c > 0$ such that, for $t \in [0, t_1)$,
	$\lambda_a^t, \lambda_b^t \in I$,
	and every other eigenvalue of $-\Delta_{g_t}$
	is at distance at least $c$ from $I$
	(we set $\lambda_a^0 = \lambda_b^0 = \Lambda$).
	For $t \in [0, t_1)$,
	the projection $P_t$ is the spectral projection of $-\Delta_{g_t}$
	associated with the eigenvalues in $I$,
	given by the Riesz formula
	\[
		P_t
		=
		-\frac{1}{2\pi i}\oint_{\mathcal{C}} (-\Delta_{g_t} - z)^{-1} \,\mathrm{d}z
	\]
	along a fixed circle $\mathcal{C}$ around $\overline{I}$
	that stays at distance at least $c/2$ from the spectrum;
	in particular, $P_t$ does not depend on the choice of the eigenfunctions,
	and $t \mapsto P_t$ is continuous on $[0, t_1)$
	in the operator norms of $C^{2,\alpha}(M)$ and $C^{0,\alpha}(M)$.
	Set $Z_0 \coloneqq (\mathrm{Id} - P_0)C^{2,\alpha}(M)$
	and $Y_0 \coloneqq (\mathrm{Id} - P_0)C^{0,\alpha}(M)$.
	After decreasing $t_1$,
	since $P_t \to P_0$,
	the maps $J_t \coloneqq (\mathrm{Id} - P_t)|_{Z_0}$
	and $P_t|_{E_0} \colon E_0 \to E_t$ are isomorphisms
	onto $E_t^\perp \cap C^{2,\alpha}(M)$ and $E_t$, respectively,
	and $(\mathrm{Id} - P_0)$ restricted to $E_t^\perp \cap C^{0,\alpha}(M)$
	is an isomorphism onto $Y_0$,
	with norms of the maps and of their inverses
	bounded uniformly in $t \in [0, t_1)$.

	For $v_0 \in E_0$, $\tilde w \in Z_0$, $\lambda \in I$ and $t \in [0, t_1)$, set
	\[
		\mathscr{F}(\tilde w, v_0, \lambda, t)
		\coloneqq
		(\mathrm{Id} - P_0)(\mathrm{Id} - P_t)
		\bigl[
			-\Delta_{g_t}u - \lambda u + \lambda u^3
		\bigr],
		\qquad
		u \coloneqq P_t v_0 + J_t\tilde w.
	\]
	The map $\mathscr{F}$ is polynomial in $(\tilde w, v_0, \lambda)$,
	with coefficients that are continuous in $t$,
	so $\mathscr{F}$ and all its derivatives with respect to $(\tilde w, v_0, \lambda)$
	are continuous in $(\tilde w, v_0, \lambda, t)$.
	Since $(\mathrm{Id} - P_0)$ is injective on $E_t^\perp \cap C^{0,\alpha}(M)$,
	the equation $\mathscr{F} = 0$ is equivalent to
	$(\mathrm{Id} - P_t)[-\Delta_{g_t}u - \lambda u + \lambda u^3] = 0$.
	One has $\mathscr{F}(0, 0, \lambda, t) = 0$ and
	\[
		D_{\tilde w}\mathscr{F}(0, 0, \lambda, t)
		=
		(\mathrm{Id} - P_0)(-\Delta_{g_t} - \lambda) J_t,
	\]
	since $P_t$ commutes with $\Delta_{g_t}$.
	By the spectral gap,
	$-\Delta_{g_t} - \lambda$ is an isomorphism
	from $E_t^\perp \cap C^{2,\alpha}(M)$ onto $E_t^\perp \cap C^{0,\alpha}(M)$
	for $\lambda \in I$,
	and by the Schauder estimates the norm of its inverse
	is bounded uniformly in $t \in [0, t_1)$ and $\lambda \in I$.
	Hence $D_{\tilde w}\mathscr{F}(0, 0, \lambda, t) \colon Z_0 \to Y_0$
	is an isomorphism with uniformly bounded inverse.
	By the implicit function theorem with parameters,
	applied on the compact set of parameters $(\lambda, t) \in \overline{I} \times [0, t_1/2]$
	(after slightly enlarging $I$ and renaming $t_1/2$ as $t_1$),
	there exist $\rho_0 > 0$ and a unique small solution
	$\tilde w = \tilde w(v_0, \lambda, t)$ of $\mathscr{F} = 0$
	for $\|v_0\| < \rho_0$,
	which is smooth in $(v_0, \lambda)$,
	with derivatives of any order continuous in $(v_0, \lambda, t)$,
	hence bounded uniformly on compact sets.
	Since $\mathscr{F}$ is odd in $(\tilde w, v_0)$,
	uniqueness gives that $\tilde w$ is odd in $v_0$,
	and since the nonlinear term is cubic,
	$\tilde w$ vanishes to third order at $v_0 = 0$, uniformly in $(\lambda, t)$.

	For $t \in (0, t_1)$,
	the eigenfunctions $\varphi_a^t$ and $\varphi_b^t$ have unit norm in $L^2(M, g_t)$
	and eigenvalues in $I$,
	so they are bounded in $C^{2,\alpha}(M)$ uniformly in $t$ by elliptic estimates.
	We set
	\[
		w_t(x, y, \lambda)
		\coloneqq
		J_t\,\tilde w\bigl((P_t|_{E_0})^{-1}(x\varphi_a^t + y\varphi_b^t), \lambda, t\bigr),
	\]
	which is defined for $x^2 + y^2 < \rho^2$ with $\rho > 0$ independent of $t$,
	belongs to $E_t^\perp \cap C^{2,\alpha}(M)$,
	is smooth, odd in $(x, y)$,
	vanishes to third order at $(x, y) = 0$,
	and has derivatives of any order bounded uniformly in $t$.
	Uniqueness of $w_t$ among small elements of $E_t^\perp \cap C^{2,\alpha}(M)$
	follows from the uniqueness of $\tilde w$,
	since every such element is $J_t\tilde w$ with $\tilde w = J_t^{-1}w$ small.
	Every solution $(u, \lambda)$ of~\eqref{eq:AC-lambda-t}
	close to $(0, \Lambda)$ can be written as $u = v + w$
	with $v = P_t u \in E_t$ and $w = (\mathrm{Id} - P_t)u$ small,
	so $w = w_t(x, y, \lambda)$ by uniqueness.
	Finally, since $-\Delta_{g_t}$ is symmetric in $L^2(M, g_t)$ and $w_t \in E_t^\perp$,
	the projection of~\eqref{eq:AC-lambda-t} onto $\varphi_a^t$ and $\varphi_b^t$
	gives $\mathscr{R}_t = 0$.
\end{proof}

For $t \in (0, t_1)$ we define the rescaled map
\[
	G_t(X, Y, m)
	\coloneqq
	\frac{1}{\lambda_a^t d_t^{3/2}}\,
	\mathscr{R}_t\bigl(\sqrt{d_t}\,X, \sqrt{d_t}\,Y, \lambda_a^t(1 + d_t m)\bigr),
\]
and we set
\begin{gather*}
	q(X, Y)
	\coloneqq
	\frac{1}{4}\int_M (X\varphi_a + Y\varphi_b)^4 \dvol_{g_0},
	\\
	G_*(X, Y, m)
	\coloneqq
	\bigl(mX - \partial_X q(X, Y),\, (m - 1)Y - \partial_Y q(X, Y)\bigr).
\end{gather*}
Note that $q(\cos\theta, \sin\theta) = p(\theta)$,
with $p$ as in~\eqref{eq:p-theta}.

\begin{lemma}[Rescaling]
	\label{lemma:rescaling}
	The map $G_t$ is smooth and odd in $(X, Y)$,
	\begin{equation}
		\label{eq:G-linear}
		G_t(0, 0, m) = 0,
		\qquad
		D_{(X,Y)}G_t(0, 0, m)
		=
		\begin{pmatrix}
			m & 0 \\
			0 & m - 1
		\end{pmatrix},
	\end{equation}
	and $G_t \to G_*$ in $C^3$ on compact subsets of $\R^3$ as $t \to 0^+$.
\end{lemma}

\begin{proof}
	Fix a compact set of $(X, Y, m)$.
	For $t$ small, $(\sqrt{d_t}X, \sqrt{d_t}Y, \lambda_a^t(1 + d_t m))$
	lies in the domain of Lemma~\ref{lemma:reduction},
	since $d_t \to 0$ and $\lambda_a^t \to \Lambda$.
	With $\lambda = \lambda_a^t(1 + d_t m)$,
	one has $\lambda - \lambda_a^t = \lambda_a^t d_t m$
	and $\lambda - \lambda_b^t = \lambda_a^t d_t (m - 1)$.
	Let $q_t$ be defined as $q$,
	with $(\varphi_a^t, \varphi_b^t, g_t)$ in place of $(\varphi_a, \varphi_b, g_0)$.
	Since $w_t$ vanishes to third order at $v = 0$, uniformly in $t$,
	\[
		\int_M (v + w_t)^3\varphi_a^t \dvol_{g_t}
		=
		d_t^{3/2}\,\partial_X q_t(X, Y)
		+ d_t^{5/2}\,\zeta_t^a(X, Y, m),
	\]
	and similarly with $\varphi_b^t$, $\partial_Y q_t$ and $\zeta_t^b$,
	where $\zeta_t^a$ and $\zeta_t^b$ are smooth, odd in $(X, Y)$,
	vanish to third order at $(X, Y) = 0$,
	and are bounded in $C^3$ on compact sets uniformly in $t$.
	Therefore
	\[
		G_t(X, Y, m)
		=
		\bigl(mX, (m - 1)Y\bigr)
		- (1 + d_t m)
		\bigl(
			\partial_X q_t + d_t\zeta_t^a,\;
			\partial_Y q_t + d_t\zeta_t^b
		\bigr),
	\]
	which gives~\eqref{eq:G-linear},
	since the second term vanishes to third order at $(X, Y) = 0$.
	Since $\varphi_a^t \to \varphi_a$ and $\varphi_b^t \to \varphi_b$ in $C^{2,\alpha}(M)$
	and $g_t \to g_0$,
	the coefficients of the quartic form $q_t$ converge to those of $q$,
	so $q_t \to q$ in $C^4$ on compact sets,
	and $d_t \to 0$, so $G_t \to G_*$ in $C^3$ on compact sets.
\end{proof}

For $\theta \in [0, \pi/2]$, define
\begin{equation}
	\label{eq:loop}
	r(\theta)
	\coloneqq
	\Bigl(-\frac{\sin 2\theta}{2p'(\theta)}\Bigr)^{1/2},
	\qquad
	m(\theta)
	\coloneqq
	\sin^2\theta + 4r(\theta)^2 p(\theta),
\end{equation}
so that $m$ is the function~\eqref{eq:m-theta}, and let
\[
	\Gamma
	\coloneqq
	\bigl\{
		\bigl(r(\theta)\cos\theta,\, r(\theta)\sin\theta,\, m(\theta)\bigr) :
		\theta \in (0, \pi/2)
	\bigr\}.
\]
Let $\Psi(r, \theta, m) \coloneqq (r\cos\theta, r\sin\theta, m)$
for $(r, \theta, m) \in \R^3$,
let $R_\theta$ be the rotation of $\R^2$ by the angle $\theta$,
and let $H_* \coloneqq (h_2, h_1) \colon \R^3 \to \R^2$, where
\[
	h_1(r, \theta, m) \coloneqq r^2 p'(\theta) + \frac{1}{2}\sin 2\theta,
	\qquad
	h_2(r, \theta, m) \coloneqq 4r^2 p(\theta) - m + \sin^2\theta.
\]
Note that $H_*$ is even in $r$ and has period $\pi$ in $\theta$.
We regard the values of $G_*$, $H_*$ and of the maps $G_t$, $H_t$ below
as column vectors.

\begin{lemma}[Limiting system]
	\label{lemma:limiting-system}
	The maps $G_*$ and $H_*$ and the curve $\Gamma$ have the following properties.
	\begin{enumerate}[label={\rm (\alph*)}]
		\item One has $G_* \circ \Psi = -r\,R_\theta H_*$ on $\R^3$.
		\item The set of zeros of $G_*$ in the region $\{X > 0, Y > 0\}$ is $\Gamma$,
			the closure of $\Gamma$ is $\Gamma \cup \{(0, 0, 0), (0, 0, 1)\}$,
			and the differential of $G_*$ has rank two at every point of $\Gamma$.
		\item The set
			$\widehat\Gamma \coloneqq \{(\pm r(\theta), \theta, m(\theta)) : \theta \in [0, \pi/2]\}$
			is a closed embedded real-analytic curve in $\R^3$,
			consisting of zeros of $H_*$
			at which $DH_*$ has rank two.
			Near $(0, 0, 0)$ it is the graph
			\[
            \widehat\Gamma_1\coloneqq\{(r, \theta_*(r), m_*(r)) : |r| < r_0\}
            \]
			of even real-analytic functions
			with $\theta_*''(0) = -2p'(0) > 0$ and $m_*''(0) = 8p(0) > 0$,
			and near $(0, \pi/2, 1)$ it is the graph
			\[
            \widehat\Gamma_2\coloneqq\{(r, \pi/2 + \sigma_*(r), 1 + \mu_*(r)) : |r| < r_0\}
            \]
			of even real-analytic functions
			with $\sigma_*''(0) = 2p'(\pi/2) < 0$ and $\mu_*''(0) = 8p(\pi/2) > 0$.
		\item The function $m$ is real-analytic on $[0, \pi/2]$,
			with $m(0) = 0$, $m(\pi/2) = 1$, $m > 0$ on $(0, \pi/2]$,
			$m'(0) = -4p(0)/p'(0) > 0$ and $m'(\pi/2) = 4p(\pi/2)/p'(\pi/2) < 0$;
			in particular, $\max_{r\in[0,\pi/2]}  m(r)> 1$.
	\end{enumerate}
\end{lemma}

\begin{proof}
	(a) One has $G_*(\cdot, \cdot, m) = -\nabla\Phi_m$, where
	\[
		\Phi_m(X, Y)
		\coloneqq
		q(X, Y) - \frac{1}{2}\bigl(mX^2 + (m - 1)Y^2\bigr).
	\]
	Since $q$ is homogeneous of degree four,
	in polar coordinates $(X, Y) = (r\cos\theta, r\sin\theta)$ we have
	\[
		\Phi_m = r^4 p(\theta) - \frac{r^2}{2}\bigl(m - \sin^2\theta\bigr),
	\]
	so that $\partial_r\Phi_m = r h_2$ and $\partial_\theta\Phi_m = r^2 h_1$.
	For $r > 0$,
	since $\nabla\Phi_m = R_\theta\,(\partial_r\Phi_m,\, r^{-1}\partial_\theta\Phi_m)^T$,
	this gives $G_* \circ \Psi = -r R_\theta (h_2, h_1)^T$.
	For $r < 0$, the identity follows from $\Psi(r, \theta, m) = \Psi(-r, \theta + \pi, m)$,
	$R_{\theta + \pi} = -R_\theta$ and the symmetries of $H_*$,
	and for $r = 0$ both sides vanish.

	(b) By~(a), for $r > 0$
	the point $\Psi(r, \theta, m)$ is a zero of $G_*$
	if and only if $h_1 = h_2 = 0$.
	For $\theta \in (0, \pi/2)$, one has $\sin 2\theta > 0$ and $p'(\theta) < 0$,
	so $h_1 = 0$ has the unique positive solution $r = r(\theta)$,
	and then $h_2 = 0$ gives $m = m(\theta)$.
	Since $p'(0) < 0$ and $p'(\pi/2) < 0$,
	one has $r(\theta) \to 0$ as $\theta \to 0^+$ and as $\theta \to (\pi/2)^-$,
	with $m(\theta) \to 0$ and $m(\theta) \to 1$ respectively.
	At a point of $\Gamma$,
	\[
		\det\frac{\partial(h_1, h_2)}{\partial(r, m)}
		=
		\det
		\begin{pmatrix}
			2rp'(\theta) & 0 \\
			8rp(\theta) & -1
		\end{pmatrix}
		= -2rp'(\theta) > 0,
	\]
	and differentiating~(a) at a zero with $r > 0$
	gives $DG_* \cdot D\Psi = -r\,R_\theta \cdot DH_*$.
	Since $D\Psi$ is invertible for $r > 0$,
	the differential of $G_*$ has rank two on $\Gamma$.

	(c) Since $r$ is real-analytic and positive on $(0, \pi/2)$,
	the two halves of $\widehat\Gamma$, namely
    \[
    \widehat\Gamma_{\pm}\coloneqq\{(\pm r(\theta), \theta, m(\theta)) : 0 < \theta < \pi/2\},
    \]
	are disjoint embedded real-analytic arcs of zeros of $H_*$,
	at which $DH_*$ has rank two by the computation in~(b).
	At $(0, 0, 0)$, the rows of $DH_*$,
	with respect to $(r, \theta, m)$, are $(0, 0, -1)$ for $h_2$ and $(0, 1, 0)$ for $h_1$,
	so $DH_*(0, 0, 0)$ has rank two and its kernel is spanned by $\partial_r$.
	By the real-analytic implicit function theorem,
	the zeros of $H_*$ near $(0, 0, 0)$ form the graph
	of real-analytic functions $(\theta_*(r), m_*(r))$, $|r| < r_0$,
	which are even, since $H_*$ is even in $r$.
	Differentiating twice the identities
	$h_1(r, \theta_*(r), m_*(r)) = 0$ and $h_2(r, \theta_*(r), m_*(r)) = 0$ at $r = 0$,
	where $\theta_*(0) = \theta_*'(0) = m_*(0) = m_*'(0) = 0$,
	we obtain $2p'(0) + \theta_*''(0) = 0$ and $8p(0) - m_*''(0) = 0$.
	In particular, $\theta_*(r) \in (0, \pi/2)$ for $0 < |r| < r_0$, after decreasing $r_0$,
	so the points of the graph with $r \neq 0$ belong to $\widehat\Gamma$;
	conversely, the points of $\widehat\Gamma$ close to $(0, 0, 0)$ lie on the graph,
	since $r(\theta) \to 0$ and $m(\theta) \to 0$ as $\theta \to 0^+$.
	The argument at $(0, \pi/2, 1)$ is the same:
	the rows of $DH_*(0, \pi/2, 1)$ are $(0, 0, -1)$ and $(0, -1, 0)$,
	and we obtain $2p'(\pi/2) - \sigma_*''(0) = 0$ and $8p(\pi/2) - \mu_*''(0) = 0$.
	Hence $\widehat\Gamma$ is a closed embedded real-analytic curve.

	(d) Since $p' \neq 0$ on $[0, \pi/2]$,
	the function $m(\theta) = \sin^2\theta - 2p(\theta)\sin 2\theta/p'(\theta)$
	is real-analytic on $[0, \pi/2]$,
	and $m > 0$ on $(0, \pi/2]$, since $p > 0$.
	At $\theta = 0$ and at $\theta = \pi/2$,
	where $\sin 2\theta = 0$ and $\cos 2\theta = \pm 1$,
	one has $(p\sin 2\theta/p')' = 2p\cos 2\theta/p'$,
	which gives the values of $m'(0)$ and $m'(\pi/2)$.
	Since $m(\pi/2) = 1$ and $m'(\pi/2) < 0$,
	one has $m > 1$ near $\pi/2$.
\end{proof}

Since $G_t(0, 0, m) = 0$ by~\eqref{eq:G-linear},
one has $G_t \circ \Psi = -r R_\theta H_t$ on $\R^3$, where
\[
	H_t(r, \theta, m)
	\coloneqq
	-R_\theta^{-1}
	\int_0^1
	D_{(X,Y)}G_t(sr\cos\theta, sr\sin\theta, m)
	\begin{pmatrix} \cos\theta \\ \sin\theta \end{pmatrix}
	\mathrm{d}s.
\]
By Lemma~\ref{lemma:limiting-system}(a) and by continuity at $r = 0$,
the same formula with $G_*$ in place of $G_t$ gives $H_*$.

\begin{lemma}[Persistence]
	\label{lemma:persistence}
	After decreasing $t_1$ if necessary,
	there exist a neighbourhood $\mathcal{K}$ of $\widehat\Gamma$ in $\R^3$
	and a neighbourhood $\mathcal{N}$ of $\overline{\Gamma} \cup (-\overline{\Gamma})$ in $\R^3$,
	where $-(X, Y, m) \coloneqq (-X, -Y, m)$,
	such that, for every $t \in (0, t_1)$:
	\begin{enumerate}[label={\rm (\alph*)}]
		\item the zeros of $H_t$ in $\mathcal{K}$
			form a closed embedded curve $\widehat\Gamma_t$ of class $C^2$,
			invariant under $(r, \theta, m) \mapsto (-r, \theta, m)$,
			which meets $\{r = 0\}$ exactly at $(0, 0, 0)$ and $(0, \pi/2, 1)$,
			and along which $DH_t$ has rank two;
			moreover, $\widehat\Gamma_t \to \widehat\Gamma$ in $C^2$ as $t \to 0^+$,
			that is, there are $C^2$ embeddings of the circle onto $\widehat\Gamma_t$
			that converge in $C^2$ to an embedding onto $\widehat\Gamma$;
		\item the set $\gamma_t \coloneqq \Psi(\widehat\Gamma_t \cap \{r > 0\})$
			is contained in $\{X > 0, Y > 0\}$,
			one has $\Psi(\widehat\Gamma_t \cap \{r < 0\}) = -\gamma_t$,
			and the zeros of $G_t$ in $\mathcal{N}$
			are the points of $\mathcal{N}$ on the $m$-axis $\{X = Y = 0\}$
			and the points of $\gamma_t \cup (-\gamma_t)$;
			at each point of $\gamma_t \cup (-\gamma_t)$,
			the differential of $G_t$ has rank two.
	\end{enumerate}
\end{lemma}

\begin{proof}
	The map $H_t$ is of class $C^2$,
	it is even in $r$ and has period $\pi$ in $\theta$,
	because $D_{(X,Y)}G_t$ is even in $(X, Y)$,
	and by~\eqref{eq:G-linear}
	\[
		H_t(0, \theta, m)
		=
		-R_\theta^{-1}
		\begin{pmatrix} m & 0 \\ 0 & m - 1 \end{pmatrix}
		\begin{pmatrix} \cos\theta \\ \sin\theta \end{pmatrix}
		=
		\begin{pmatrix} \sin^2\theta - m \\ \frac{1}{2}\sin 2\theta \end{pmatrix}
		=
		H_*(0, \theta, m).
	\]
	By Lemma~\ref{lemma:rescaling},
	$H_t \to H_*$ in $C^2$ on compact subsets of $\R^3$.

	(a) By Lemma~\ref{lemma:limiting-system}(c),
	$\widehat\Gamma$ is a compact embedded curve of zeros of $H_*$
	at which $DH_*$ has rank two.
	Covering $\widehat\Gamma$ by finitely many neighbourhoods
	in which the implicit function theorem applies to $H_*$,
	with constants that are uniform for maps $C^2$-close to $H_*$,
	we obtain a neighbourhood $\mathcal{K}$ of $\widehat\Gamma$,
	which we may take invariant under $(r, \theta, m) \mapsto (-r, \theta, m)$,
	such that, for $t$ small,
	the zeros of $H_t$ in $\mathcal{K}$ form a closed embedded curve $\widehat\Gamma_t$
	of class $C^2$,
	along which $DH_t$ has rank two,
	and $\widehat\Gamma_t \to \widehat\Gamma$ in $C^2$.
	Since $H_t$ is even in $r$,
	the set $\widehat\Gamma_t$ is invariant under $(r, \theta, m) \mapsto (-r, \theta, m)$.
	The points $(0, 0, 0)$ and $(0, \pi/2, 1)$ are zeros of $H_t$,
	because $H_t(0, \cdot, \cdot) = H_*(0, \cdot, \cdot)$,
	so they lie on $\widehat\Gamma_t$.
	Near them, by Lemma~\ref{lemma:limiting-system}(c),
	$\widehat\Gamma_t$ is the graph over $r$
	of even functions $(\theta_t, m_t)$ and $(\pi/2 + \sigma_t, 1 + \mu_t)$
	of class $C^2$,
	which converge in $C^2$ to $(\theta_*, m_*)$ and $(\pi/2 + \sigma_*, 1 + \mu_*)$;
	after shrinking $\mathcal{K}$,
	$|r|$ is bounded away from zero on the rest of $\mathcal{K}$,
	so $\widehat\Gamma_t$ meets $\{r = 0\}$ exactly at these two points.

	(b) Since $\theta_t$ is even, $\theta_t(0) = 0$,
	and $\theta_t'' \to \theta_*''$ uniformly,
	with $\theta_*'' > 0$ near $0$,
	one has $\theta_t(r) > 0$ for $0 < |r| < r_0$ and $t$ small;
	in the same way, $\sigma_t(r) < 0$ for $0 < |r| < r_0$.
	On the rest of $\widehat\Gamma_t$,
	$\theta$ is close to its values on $\widehat\Gamma \cap \{|r| \geq r_0/2\}$,
	which form a compact subset of $(0, \pi/2)$.
	Hence $\theta \in (0, \pi/2)$ on $\widehat\Gamma_t \cap \{r \neq 0\}$,
	so that $\gamma_t \subset \{X > 0, Y > 0\}$,
	and $\Psi(\widehat\Gamma_t \cap \{r < 0\}) = -\gamma_t$,
	since $\Psi(-r, \theta, m) = -\Psi(r, \theta, m)$.
	For $r \neq 0$,
	the point $\Psi(r, \theta, m)$ is a zero of $G_t$
	if and only if $H_t(r, \theta, m) = 0$,
	and at such a point $DG_t \cdot D\Psi = -r\,R_\theta \cdot DH_t$,
	so $DG_t$ has rank two on $\gamma_t \cup (-\gamma_t)$.

	It remains to construct $\mathcal{N}$.
	The function $H_*(0, \theta, m) = (\sin^2\theta - m, \frac{1}{2}\sin 2\theta)$
	vanishes only for $\theta \in \pi\mathbb{Z}$ and $m = 0$,
	and for $\theta \in \pi/2 + \pi\mathbb{Z}$ and $m = 1$.
	Since $H_t(0, \cdot, \cdot) = H_*(0, \cdot, \cdot)$
	and the first derivatives of $H_t$ are bounded on compact sets uniformly in $t$,
	for every $\omega > 0$ there is $\rho > 0$ such that,
	for $t$ small, every zero of $H_t$ with $|r| \leq \rho$ and $|m| \leq \rho$
	has $\theta$ at distance less than $\omega$ from $\pi\mathbb{Z}$,
	and every zero with $|r| \leq \rho$ and $|m - 1| \leq \rho$
	has $\theta$ at distance less than $\omega$ from $\pi/2 + \pi\mathbb{Z}$.
	Let $B$ and $B'$ be the open sets of points $(X, Y, m)$
	with $X^2 + Y^2 < \rho^2$ and, respectively, $|m| < \rho$ and $|m - 1| < \rho$.
	A point of $B$ off the $m$-axis can be written as $\Psi(r, \theta, m)$
	with $0 < |r| < \rho$ and $|\theta| \leq \pi/2$,
	and, if it is a zero of $G_t$,
	then $|\theta| < \omega$, so $(r, \theta, m) \in \mathcal{K}$
	for $\omega$ and $\rho$ small,
	and hence $(r, \theta, m) \in \widehat\Gamma_t$.
	The same holds for $B'$, with $|\theta - \pi/2| < \omega$.
	Let $\mathcal{N} \coloneqq B \cup B' \cup \Psi(\mathcal{K} \cap \{r \neq 0\})$,
	which is a neighbourhood of $\overline{\Gamma} \cup (-\overline{\Gamma})$,
	since $\Psi$ is a local diffeomorphism on $\{r \neq 0\}$.
	By what we have shown,
	the zeros of $G_t$ in $\mathcal{N}$ off the $m$-axis
	are the images under $\Psi$ of points of $\widehat\Gamma_t \cap \{r \neq 0\}$,
	that is, the points of $\gamma_t \cup (-\gamma_t)$.
\end{proof}

\begin{proof}[Proof of Proposition~\ref{proposition:family}]
	Let $t_1$, $\mathcal{N}$ and $\gamma_t$ be as in Lemma~\ref{lemma:persistence};
	we may assume that $\mathcal{N}$ is bounded.
	For $t \in (0, t_1)$ and $(X, Y, m)$ in a neighbourhood of $\overline{\mathcal{N}}$, set
	\[
		\Theta_t(X, Y, m)
		\coloneqq
		\bigl(v + w_t(x, y, \lambda),\, \lambda\bigr),
		\quad
		(x, y) = \sqrt{d_t}\,(X, Y),
		\quad
		v = x\varphi_a^t + y\varphi_b^t,
		\quad
		\lambda = \lambda_a^t(1 + d_t m),
	\]
	which is defined, after decreasing $t_1$, by Lemma~\ref{lemma:reduction}.
	The map $\Theta_t$ is smooth and injective,
	and its inverse is the restriction of the continuous affine map
	\[
		(u, \lambda)
		\longmapsto
		\Bigl(
			\frac{\langle u, \varphi_a^t\rangle}{\sqrt{d_t}},\,
			\frac{\langle u, \varphi_b^t\rangle}{\sqrt{d_t}},\,
			\frac{\lambda - \lambda_a^t}{\lambda_a^t d_t}
		\Bigr),
	\]
	where $\langle\cdot,\cdot\rangle$ is the inner product of $L^2(M, g_t)$;
	in particular, $\Theta_t$ is an injective immersion.
	By Lemmas~\ref{lemma:reduction} and~\ref{lemma:rescaling},
	$(X, Y, m)$ is a zero of $G_t$
	if and only if $\Theta_t(X, Y, m)$ is a solution of~\eqref{eq:AC-lambda-t}.
	Since $w_t$ vanishes to third order at $(x, y) = 0$, uniformly in $t$,
	there is $C > 0$, independent of $t$,
	such that $\|u\|_{C^{2,\alpha}} \leq C\sqrt{d_t}$
	for $(u, \lambda) \in \Theta_t(\mathcal{N})$.
	Throughout the proof, we identify $(u, \lambda)$ with $(u, \eps)$, $\eps = \lambda^{-1/2}$.

	(i) Let
	$L_t \coloneqq \Theta_t\bigl(\gamma_t \cup (-\gamma_t) \cup \{(0, 0, 0), (0, 0, 1)\}\bigr)$.
	By Lemma~\ref{lemma:persistence},
	$\Psi$ maps the closed curve $\widehat\Gamma_t$ bijectively
	onto $\gamma_t \cup (-\gamma_t) \cup \{(0, 0, 0), (0, 0, 1)\}$,
	so $L_t$ is homeomorphic to a circle.
	The points of $L_t$ other than $\Theta_t(0, 0, 0) = (0, \lambda_a^t)$
	and $\Theta_t(0, 0, 1) = (0, \lambda_b^t)$
	are nonconstant solutions,
	because $P_t u = v \neq 0$,
	whereas the constants are orthogonal to $E_t$ in $L^2(M, g_t)$.
	In particular, $(0, \eps_k(g_t))$ and $(0, \eps_{k+1}(g_t))$ belong to $\mathscr{S}$.
	We claim that $\mathscr{S}$ coincides with $L_t$ near $L_t$.
	Let $(u, \lambda) \in \mathscr{S}$ be close to $L_t$.
	Since $L_t$ is close to $(0, \Lambda)$,
	Lemma~\ref{lemma:reduction} gives $u = v + w_t(x, y, \lambda)$
	with $v = P_t u$ and $\mathscr{R}_t(x, y, \lambda) = 0$,
	so $(X, Y, m) \coloneqq \Theta_t^{-1}(u, \lambda)$ is a zero of $G_t$,
	close to the compact set $\Theta_t^{-1}(L_t) \subset \mathcal{N}$,
	and hence in $\mathcal{N}$.
	By Lemma~\ref{lemma:persistence}(b),
	either $(X, Y, m) \in \gamma_t \cup (-\gamma_t)$,
	or $X = Y = 0$.
	In the latter case $u = 0$,
	and $(0, \lambda) \in \mathscr{S}$ with $\lambda$ close to $\lambda_a^t$ or to $\lambda_b^t$;
	as in the proof of Theorem~\ref{theorem:global}(b),
	the implicit function theorem shows that $\lambda$ is an eigenvalue of $-\Delta_{g_t}$,
	so $\lambda \in \{\lambda_a^t, \lambda_b^t\}$.
	This proves the claim.
	Hence $L_t$ is open and closed in $\mathscr{S}$,
	and, being connected, it is a connected component of $\mathscr{S}$,
	so that $\mathscr{C}_k = \mathscr{C}_{k+1} = L_t$, which is compact.
	By Lemma~\ref{lemma:persistence}(a) and Lemma~\ref{lemma:limiting-system}(c),(d),
	for $t$ small one has $0 \leq m \leq 1 + \max m$ on $\gamma_t$:
	near $(0, 0, 0)$, $m = m_t(r)$ with $m_t$ even and $m_t'' > 0$,
	and elsewhere $m$ is close to the values of $m$ on $\Gamma$,
	which are bounded away from $0$ away from $(0, 0, 0)$.
	Since $\lambda = \lambda_a^t(1 + d_t m)$,
	this gives the bounds on $\eps$, after increasing $C$.
	By~(ii) below and the real-analytic implicit function theorem,
	as in the proof of Theorem~\ref{theorem:generic}(a),
	$\mathscr{S}$ is a real-analytic embedded curve near every point of $L_t$
	other than $(0, \eps_k(g_t))$ and $(0, \eps_{k+1}(g_t))$,
	and near these two points it is the real-analytic curve of Theorem~\ref{theorem:local}(a).
	Hence $L_t$ is a real-analytic embedded closed curve.
	Finally, $\eps$ is bounded away from $0$ on $L_t$,
	so condition~(i) of Theorem~\ref{theorem:global}(b) fails.

	(ii) Let $(u, \lambda) = \Theta_t(X, Y, m)$ with $(X, Y, m) \in \gamma_t \cup (-\gamma_t)$,
	and let $G(u, \lambda) \coloneqq -\Delta_{g_t} u - \lambda(u - u^3)$,
	so that $F_{g_t}(u, \eps) = \eps^2 G(u, \eps^{-2})$.
	By a standard property of the Lyapunov--Schmidt reduction,
	$D_{(u,\lambda)}G(u, \lambda)$ is onto $C^{0,\alpha}(M)$
	if and only if $D_{(x,y,\lambda)}\mathscr{R}_t(x, y, \lambda)$ is onto $\R^2$:
	indeed, $(\mathrm{Id} - P_t)D_u G(u, \lambda)$
	maps $E_t^\perp \cap C^{2,\alpha}(M)$ isomorphically onto $E_t^\perp \cap C^{0,\alpha}(M)$,
	as in the proof of Lemma~\ref{lemma:reduction},
	and $\mathscr{R}_t = -\bigl(\langle G, \varphi_a^t\rangle, \langle G, \varphi_b^t\rangle\bigr)$
	along $u = v + w_t(x, y, \lambda)$.
	Since $D G_t(X, Y, m)$ has rank two by Lemma~\ref{lemma:persistence}(b),
	$D_{(u,\lambda)}G(u, \lambda)$ is onto,
	and so is the differential of $F_{g_t}$
	with respect to $(u, \eps)$.
	By Lemma~\ref{lemma:transversal}, the solution is transversal.
	By Lemma~\ref{lemma:limiting-system}(d) and Lemma~\ref{lemma:persistence}(a),
	for $t$ small the maximum of $m$ on $\gamma_t$ is larger than $1$,
	that is, $\lambda > \lambda_a^t(1 + d_t) = \lambda_b^t$
	at some point of $L_t$,
	where $\eps < \eps_{k+1}(g_t)$.

	(iii) By Lemma~\ref{lemma:limiting-system}(c),(d)
	and the additional assumption,
	the restriction of $m$ to the closed curve $\widehat\Gamma$
	has exactly four critical points, all nondegenerate:
	the points $(0, 0, 0)$ and $(0, \pi/2, 1)$,
	which are nondegenerate minima, since $m_*''(0) > 0$ and $\mu_*''(0) > 0$,
	and the two points $(\pm r(\theta^*), \theta^*, m(\theta^*))$,
	where $\theta^*$ is the critical point of $m$ in $(0, \pi/2)$;
	here we use that $\theta$ is a regular parameter
	on each of the two halves of $\widehat\Gamma \cap \{r \neq 0\}$,
	and that $m_*'(r) \neq 0$ and $\mu_*'(r) \neq 0$ for $0 < |r| < r_0$,
	after decreasing $r_0$.
	By Lemma~\ref{lemma:persistence}(a),
	the restriction of $m$ to $\widehat\Gamma_t$ converges in $C^2$
	to its restriction to $\widehat\Gamma$,
	in the parametrizations given there,
	so for $t$ small it has exactly four critical points, all nondegenerate,
	close to those on $\widehat\Gamma$;
	two of them are $(0, 0, 0)$ and $(0, \pi/2, 1)$,
	since $m_t$ and $\mu_t$ are even.
	Hence the restriction of $m$ to $\gamma_t$
	has exactly one critical point, which is nondegenerate,
	and the same holds on $-\gamma_t$.
	Since $\Theta_t$ is an injective immersion
	and $\Psi$ is a local diffeomorphism on $\{r \neq 0\}$,
	$\Theta_t \circ \Psi$ restricted to $\widehat\Gamma_t \cap \{r > 0\}$
	is a regular parametrization of the arc $\Theta_t(\gamma_t)$ of $L_t$,
	along which $\eps = (\lambda_a^t(1 + d_t m))^{-1/2}$
	is a strictly decreasing function of $m$.
	Therefore $\eps$ has exactly one critical point on $\Theta_t(\gamma_t)$,
	which is nondegenerate,
	and the same holds on $\Theta_t(-\gamma_t)$,
	which is the image of $\Theta_t(\gamma_t)$ under $u \mapsto -u$,
	since $w_t$ is odd.
	By~(ii) and by Proposition~\ref{proposition:sign-invariant}(a),
	a solution on them is degenerate if and only if it is a critical point of $\eps$.
	This gives the degenerate solutions $(\pm u_t^*, \eps_t^*)$.
	Finally, on each of the two subarcs
	into which $(u_t^*, \eps_t^*)$ divides $\Theta_t(\gamma_t)$,
	the solutions are nondegenerate,
	so the Morse index is constant,
	by the continuity of the spectrum;
	by Theorem~\ref{theorem:local}(d),
	applied near $(0, \eps_k(g_t))$ and near $(0, \eps_{k+1}(g_t))$,
	it is $k$ on the subarc that ends at $(0, \eps_k(g_t))$
	and $k + 1$ on the other one.
	The same holds on $\Theta_t(-\gamma_t)$, by the symmetry $u \mapsto -u$.
\end{proof}

\begin{remark}
	\label{remark:no-loop}
	The proof of Lemma~\ref{lemma:limiting-system}
	also describes what happens when the monotonicity hypothesis fails.
	The nontrivial zeros of $G_*$ are parametrized
	by the angles $\theta$ for which $-\sin 2\theta/p'(\theta) > 0$,
	through~\eqref{eq:loop}.
	Assume $p'(0)\,p'(\pi/2) \neq 0$.
	As in Lemma~\ref{lemma:limiting-system}(c),
	where $\theta_*''(0) = -2p'(0)$ and $\sigma_*''(0) = 2p'(\pi/2)$,
	the arc of zeros starting at $(0, 0, 0)$
	enters the quadrant $\theta \in (0, \pi/2)$ if $p'(0) < 0$
	and the quadrant $\theta \in (-\pi/2, 0)$ if $p'(0) > 0$,
	and the arc starting at $(0, 0, 1)$
	enters the quadrant $\theta \in (0, \pi/2)$ if $p'(\pi/2) < 0$
	and the quadrant $\theta \in (\pi/2, \pi)$,
	which is identified with $(-\pi/2, 0)$ by the symmetry $(X, Y) \mapsto -(X, Y)$,
	if $p'(\pi/2) > 0$.
	If the two arcs enter different quadrants,
	or if $p'$ vanishes in the quadrant that both enter,
	that is, if $p' < 0$ on $[0, \pi/2]$
	holds for neither choice of the sign of $\varphi_b$,
	then each arc ends at a zero of $p'$, where $r(\theta) \to +\infty$,
	so the two arcs leave every compact set without meeting.
	In this case the two branches do not reconnect
	within the region where the rescaled analysis is valid,
	namely for amplitudes of order $\sqrt{d_t}$
	and $|\lambda - \lambda_a^t|$ of order $\lambda_a^t d_t$.
\end{remark}

\begin{remark}
	\label{remark:detached}
	Under the hypotheses of Proposition~\ref{proposition:family},
	the limiting system has other nontrivial zeros besides $\Gamma$ and $-\Gamma$.
	Indeed, $p$ has period $\pi$,
	$p'(-\pi/2) = p'(\pi/2) < 0$ and $p'(0) < 0$,
	and $\int_{-\pi/2}^{\pi/2} p'(\theta)\,\mathrm{d}\theta = 0$,
	so the set of $\theta \in (-\pi/2, 0)$ with $p'(\theta) > 0$ is nonempty,
	and its closure is contained in $(-\pi/2, 0)$.
	On each connected component of this set,
	formula~\eqref{eq:loop} defines an arc of zeros of $G_*$
	in the region $\{X > 0, Y < 0\}$,
	along which $r(\theta) \to +\infty$ at both ends.
	Such an arc does not meet the trivial zeros,
	and $m$ has an interior minimum along it.
	These arcs leave the region where the rescaled analysis is valid,
	and we do not know whether they correspond to components of $\mathscr{S}$
	disjoint from the trivial solution;
	they motivate the dashed curves in Figure~\ref{fig:bifurcation}(b).
\end{remark}

\begin{remark}
	\label{remark:one-side}
	Assume that the family $(g_t)$ is of class $C^1$
	and extends to $t \in (-t_0, t_0)$,
	for instance $g_t = g_0 + th$,
	and that the first-order splitting of the double eigenvalue is nonzero.
	For the family $(g_{-t})_{t \in [0, t_0)}$
	the roles of the two eigenvalues are exchanged:
	the eigenfunctions of $\lambda_k(g_{-t})$ and $\lambda_{k+1}(g_{-t})$
	converge to $\pm\varphi_b$ and $\pm\varphi_a$, respectively,
	so the function $p$ associated with this family
	is $\tilde p(\theta) = p(\pi/2 - \theta)$, up to $\theta \mapsto -\theta$.
	If $p' < 0$ on $[0, \pi/2]$,
	then $\tilde p' > 0$ on $[0, \pi/2]$,
	and since $\tilde p$ has period $\pi$,
	$\tilde p'$ changes sign on $(-\pi/2, 0)$.
	Hence hypothesis~(c) of Proposition~\ref{proposition:family}
	fails for the family $(g_{-t})$
	for both choices of the sign of $\varphi_b$,
	and by Remark~\ref{remark:no-loop}
	no loop with amplitudes of order $\sqrt{d_t}$ forms for $t < 0$.
\end{remark}

\subsection{A condition on the metric with the double eigenvalue}%
\label{subsec:g0}

Let $\Lambda > 0$ be an eigenvalue of $-\Delta_{g_0}$ of multiplicity two,
with eigenspace $E$.
In this section, norms, inner products and pointwise operations
are taken with respect to $g_0$.
For a smooth symmetric $2$-tensor $h\in {\rm Sym}_2(E)$,
let $Q_h$ be the symmetric bilinear form on $E$ given by
\[
	Q_h(\varphi, \psi)
	\coloneqq
	-\int_M \langle h, T(\varphi, \psi)\rangle \dvol_{g_0},
\]
where
\[
	T(\varphi, \psi)
	\coloneqq
	\frac{1}{2}(d\varphi \otimes d\psi + d\psi \otimes d\varphi)
	- \frac{1}{2}\bigl(\langle d\varphi, d\psi\rangle - \Lambda\varphi\psi\bigr) g_0.
\]

\begin{lemma}
	\label{lemma:splitting}
	The forms $Q_h$ have the following properties.
	\begin{enumerate}[label={\rm (\alph*)}]
		\item For every symmetric bilinear form $B$ on $E$
			there exist a smooth symmetric $2$-tensor $h$ and $c \in \R$
			such that $Q_h = B + c\,\langle\cdot, \cdot\rangle_{L^2}$ on $E$.
		\item Assume that $\lambda_k(g_0) = \lambda_{k+1}(g_0) = \Lambda$,
			let $h$ be a smooth symmetric $2$-tensor,
			and let $(\varphi_a, \varphi_b)$ be an orthonormal basis of $E$ in $L^2(M, g_0)$
			such that $Q_h(\varphi_a, \varphi_b) = 0$
			and $Q_h(\varphi_a, \varphi_a) < Q_h(\varphi_b, \varphi_b)$.
			Then, for $t_0 > 0$ small,
			the family $g_t \coloneqq g_0 + th$, $t \in [0, t_0)$,
			satisfies hypotheses~{\rm (a)} and~{\rm (b)}
			of Proposition~\ref{proposition:family},
			with limit basis $(\varphi_a, \varphi_b)$.
	\end{enumerate}
\end{lemma}

\begin{proof}
    We divide the proof into two parts:

	(a) The quotient of the space of symmetric bilinear forms on $E$
	by the multiples of the inner product is two-dimensional.
	If the image of $h \mapsto Q_h$ in this quotient were not the whole quotient,
	there would be a nonzero linear functional on symmetric forms
	vanishing on the inner product and on every $Q_h$.
	In an orthonormal basis $(\psi_1, \psi_2)$ of $E$ that diagonalizes it,
	such a functional has the form $B \mapsto \mu\bigl(B(\psi_1, \psi_1) - B(\psi_2, \psi_2)\bigr)$,
	with $\mu \neq 0$.
	Hence, it holds
    \[
    \int_M \langle h, T(\psi_1, \psi_1) - T(\psi_2, \psi_2)\rangle \dvol_{g_0} = 0 \quad {\rm for \ all} \quad h\in {\rm Sym_2(E)}\]
    so $T(\psi_1, \psi_1) = T(\psi_2, \psi_2)$ on $M$.
	Taking the traceless parts, the covectors $\omega = d\psi_1(x)$ and $\eta = d\psi_2(x)$
	satisfy $\omega \otimes \omega - \eta \otimes \eta = c\, g_0$ at every $x \in M$,
	with $c = (|\omega|^2 - |\eta|^2)/N$.
	This implies $\omega = \pm\eta$:
	if $N \geq 3$, the left-hand side has rank at most two, so $c = 0$;
	if $N = 2$, in an orthonormal frame the traceless part of $\omega \otimes \omega$
	is determined by the complex number $(\omega_1 - i\omega_2)^2$,
	which determines $\omega$ up to sign.
	Hence $|d\psi_1| = |d\psi_2|$,
	and since
    \[
    \tr T(\psi, \psi) = (1 - N/2)|d\psi|^2 + (N/2)\Lambda\psi^2,
    \]
	we obtain $\psi_1^2 = \psi_2^2$ on $M$.
	The functions $\psi_1 - \psi_2$ and $\psi_1 + \psi_2$
	are eigenfunctions of $-\Delta_{g_0}$ whose product vanishes.
	By the unique continuation theorem~\cite[Section~5, Remark~3]{aronszajn-krzywicki-szarski62},
	a nonzero eigenfunction does not vanish on a nonempty open set,
	so, if both were nonzero,
	their zero sets would be closed sets with empty interior whose union is $M$,
	which is impossible.
	Hence $\psi_1 = \pm\psi_2$, which contradicts their orthogonality.

	(b) Let $\rho_t \coloneqq \dvol_{g_t}/\dvol_{g_0}$,
	so that $f \mapsto \rho_t^{1/2} f$ is a unitary map
	from $L^2(M, g_t)$ onto $L^2(M, g_0)$,
	and let $A(t) \coloneqq \rho_t^{1/2}(-\Delta_{g_t})\rho_t^{-1/2}$,
	a self-adjoint operator in $L^2(M, g_0)$ with domain $H^2(M)$,
	unitarily equivalent to $-\Delta_{g_t}$.
	For $|t|$ small, the coefficients of $A(t)$ are real-analytic in $t$,
	so $(A(t))$ is a self-adjoint holomorphic family of type~(A),
	and by Rellich's theorem~\cite[Theorem~VII.3.9]{kato95}
	the eigenvalues of $A(t)$ close to $\Lambda$
	are given by two real-analytic functions $\Lambda_\pm(t)$ with $\Lambda_\pm(0) = \Lambda$,
	with real-analytic eigenprojections $P_\pm(t)$.
	Moreover, using ~\cite[Sections~II.2.3 and~VII.3.1]{kato95}, it holds that $\Lambda_\pm'(0)$ are the eigenvalues,
	and $P_\pm(0)$ the corresponding eigenprojections,
	of the restriction to $E$ of the derivative at $t = 0$
	of the quadratic form
	\[
		a_t(f)
		\coloneqq
		\langle A(t)f, f\rangle_{L^2(M, g_0)}
		=
		\int_M |d(\rho_t^{-1/2}f)|_{g_t}^2 \dvol_{g_t}.
	\]
	For $\varphi \in E$,
	using $\rho_t = 1 + \frac{t}{2}\tr h + O(t^2)$
	and $|\omega|_{g_t}^2 = |\omega|^2 - t\langle h, \omega \otimes \omega\rangle + O(t^2)$,
	we obtain
	\[
		\frac{d}{dt}\Big|_{t=0} a_t(\varphi)
		=
		-\int_M \langle h, d\varphi \otimes d\varphi\rangle \dvol_{g_0}
		- \frac{1}{2}\int_M \varphi\,\langle d(\tr h), d\varphi\rangle \dvol_{g_0},
	\]
	and since $\Delta(\varphi^2) = 2|d\varphi|^2 - 2\Lambda\varphi^2$,
	an integration by parts gives
	\[
    -\frac{1}{2}\int_M \varphi\,\langle d(\tr h), d\varphi\rangle \dvol_{g_0}
	= \frac{1}{2}\int_M \tr h\,(|d\varphi|^2 - \Lambda\varphi^2) \dvol_{g_0}.
    \]
	Hence the derivative of $a_t$ on $E$ is $Q_h$,
	so $\Lambda_-'(0) = Q_h(\varphi_a, \varphi_a) < \Lambda_+'(0) = Q_h(\varphi_b, \varphi_b)$,
	and $P_-(0)$ and $P_+(0)$ are the orthogonal projections onto $\R\varphi_a$ and $\R\varphi_b$.
	Using that
    \[
    \lambda_{k-1}(g_0) < \Lambda < \lambda_{k+2}(g_0)
    \]
	and the eigenvalues depend continuously on $t$,
	for $t > 0$ small one has
	\[
    \lambda_k(g_t) = \Lambda_-(t) < \lambda_{k+1}(g_t) = \Lambda_+(t),
    \]
	and the functions
	\[
		\varphi_k^t \coloneqq \frac{\rho_t^{-1/2}P_-(t)\varphi_a}{\|P_-(t)\varphi_a\|_{L^2(M, g_0)}},
		\qquad
		\varphi_{k+1}^t \coloneqq \frac{\rho_t^{-1/2}P_+(t)\varphi_b}{\|P_+(t)\varphi_b\|_{L^2(M, g_0)}}
	\]
	are eigenfunctions of $-\Delta_{g_t}$ associated with these eigenvalues,
	with unit norm in $L^2(M, g_t)$,
	which converge to $\varphi_a$ and $\varphi_b$ in $L^2(M)$ as $t \to 0^+$.
\end{proof}

\begin{proof}[Proof of Theorem~\ref{theorem:reconnection}]
	Let $\varphi_a$ and $\varphi_b$ be as in the statement.
	By Lemma~\ref{lemma:splitting}(a),
	there is a smooth symmetric $2$-tensor $h$
	such that, in the basis $(\varphi_a, \varphi_b)$,
	$Q_h$ is diagonal with $Q_h(\varphi_a, \varphi_a) < Q_h(\varphi_b, \varphi_b)$,
	and by Lemma~\ref{lemma:splitting}(b)
	the family $g_t \coloneqq g_0 + th$, $t \in [0, t_0)$,
	satisfies all the hypotheses of Proposition~\ref{proposition:family},
	with limit basis $(\varphi_a, \varphi_b)$.

	For $\eta > 0$,
	let $\mathscr{U}_\eta$ be the set of smooth metrics $g$
	with $\|g - g_0\|_{C^3} < \eta$
	and
    \[
    \lambda_{k-1}(g) < \lambda_k(g) < \lambda_{k+1}(g) < \lambda_{k+2}(g)
    \]
	for which there exist eigenfunctions $\varphi_k^g$ and $\varphi_{k+1}^g$ of $-\Delta_g$,
	associated with $\lambda_k(g)$ and $\lambda_{k+1}(g)$
	and with unit norm in $L^2(M, g)$,
	such that
	\[\|\varphi_k^g - \varphi_a\|_{L^2(M, g_0)} + \|\varphi_{k+1}^g - \varphi_b\|_{L^2(M, g_0)} < \eta.
    \]
	After the unitary conjugation $f \mapsto (\dvol_g/\dvol_{g_0})^{1/2} f$
	to $L^2(M, g_0)$, as in the proof of Lemma~\ref{lemma:splitting}(b),
	the quadratic forms of $-\Delta_g$ depend continuously on $g$ in the $C^1$ topology,
	so the eigenvalues and the spectral projections of isolated simple eigenvalues,
	given by the Riesz formula,
	depend continuously on $g$~\cite[Theorems~VI.3.6 and~IV.3.16]{kato95};
	hence $\mathscr{U}_\eta$ is open in the $C^\infty$ topology,
	and it contains $g_t$ for $t > 0$ small.
	We claim that, for $\eta$ small,
	there is $C > 0$ such that
	the conclusions~(i) and~(ii) of Proposition~\ref{proposition:family}
	hold for every $g \in \mathscr{U}_\eta$,
	with
    \[
    d_g \coloneqq \frac{\lambda_{k+1}(g) - \lambda_k(g))}{\lambda_k(g)}
    \]
    in place of $d_t$
	and with this constant $C$.
	Otherwise, there are metrics $g_i \in \mathscr{U}_{1/i}$
	for which~(i) and~(ii) fail with the constant $C = i$.
	Then $g_i \to g_0$ in the $C^3$ topology,
	and suitable normalized eigenfunctions converge to $\varphi_a$ and $\varphi_b$ in $L^2(M)$,
	so, by the remark at the beginning of this section,
	the proof of Proposition~\ref{proposition:family} applies to the sequence $(g_i)$
	and gives $C_* > 0$ and $i_0$ such that~(i) and~(ii) hold for $g_i$, $i \geq i_0$,
	with the constant $C_*$,
	hence with the constant $i \geq C_*$ for $i$ large,
	a contradiction.
	Fix such an $\eta$.
	Given a neighbourhood $\mathscr{V}$ of $g_0$ in the $C^\infty$ topology,
	the set $\mathscr{U} \coloneqq \mathscr{U}_\eta \cap \mathscr{V}$
	is open, and it is nonempty,
	since it contains $g_t$ for $t > 0$ small.
	For $g \in \mathscr{U}$,
	conclusion~(i) of Proposition~\ref{proposition:family}
	gives conclusion~(i) of Theorem~\ref{theorem:reconnection}:
	$\mathscr{C}_k = \mathscr{C}_{k+1}$ is a compact real-analytic closed curve,
	and since $d_g \to 0$ as $g \to g_0$ in $\mathscr{U}$,
	the bounds $\|u\|_{C^{2,\alpha}} \leq C\sqrt{d_g}$
	and $(1 + C d_g)^{-1/2}\,\eps_k(g) \leq \eps \leq \eps_k(g)$
	show that it shrinks to $(0, \eps_k(g_0))$;
	in particular, $\eps$ is bounded away from $0$ on $\mathscr{C}_k$.
	This proves Proposition~\ref{proposition:family}(ii).
\end{proof}

\begin{proof}[Proof of Corollary~\ref{corollary:generic-circle}]
	The space of smooth metrics is a Baire space,
	being an open subset of a Fr\'echet space,
	so the residual set $\mathscr{G}_{\mathrm{s}}$
	is dense, and its intersection with the open set $\mathscr{U}$
	is dense in $\mathscr{U}$.
	For such a metric $g$,
	$\mathscr{S}$ is a one-dimensional manifold,
	and the component $\mathscr{C}_k = \mathscr{C}_{k+1}$ is compact
	and contains two bifurcation points,
	so it is a circle as in Theorem~\ref{theorem:generic}(b)(ii).
\end{proof}

\section{Numerical evidence on the two-sphere}%
\label{sec:numerics}

In this section we report computations
indicating that the hypothesis of Theorem~\ref{theorem:reconnection}
is satisfied by explicit metrics on $S^2$ close to the round one, with $k = 4$,
and we follow the reconnected branch numerically.
This is numerical evidence and not a proof.
We denote by $g_{\mathrm{round}}$ the round metric on $S^2$
and by $\mathcal{H}_2$ the space of spherical harmonics of degree $2$,
that is, the eigenspace of $-\Delta_{g_{\mathrm{round}}}$ associated with the eigenvalue $6$,
which has dimension $5$.

\begin{figure}[!ht]
	\centering
	\includegraphics[width=\textwidth]{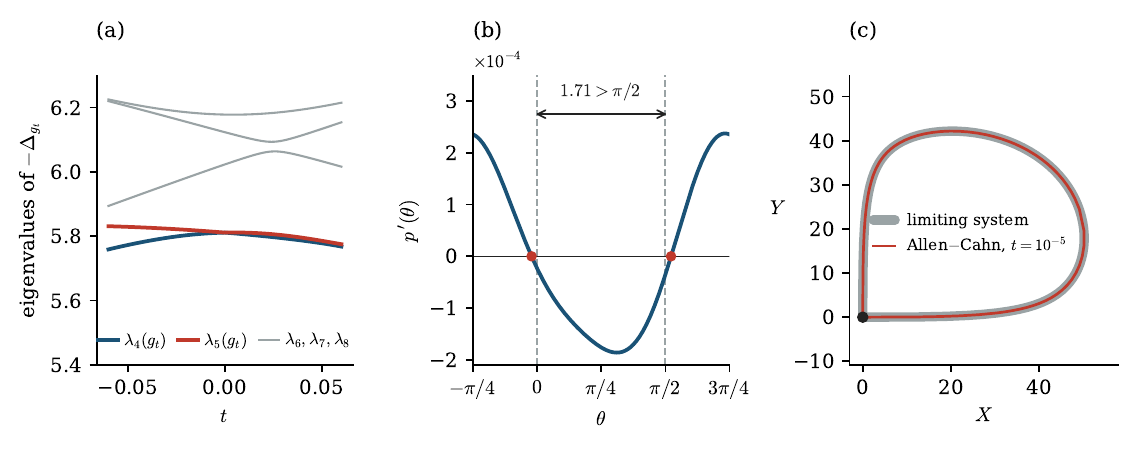}
	\caption{Numerical evidence for the hypothesis of Theorem~\ref{theorem:reconnection}
		on $(S^2, g_t)$.
		(a)~The eigenvalues $\lambda_4(g_t)$ and $\lambda_5(g_t)$ coincide at $t = 0$,
		where the analytic branches cross
		(cf.\ Remark~\ref{remark:one-side}).
		(b)~The derivative of the function $p$ of~\eqref{eq:p-theta}
		in the limiting basis, on a full period:
		it has two zeros,
		the interval between them where $p' < 0$ has length $1.71 > \pi/2$,
		and the basis is chosen so that $[0, \pi/2]$ (dashed lines) lies in this interval.
		(c)~The branch bifurcating from $(0, \eps_4(g_t))$ for $t = 10^{-5}$,
		in the coordinates $X = \langle u, \varphi_a^t\rangle/\sqrt{d_t}$
		and $Y = \langle u, \varphi_b^t\rangle/\sqrt{d_t}$,
		where the inner product is that of $L^2(S^2, g_t)$:
		it leaves the trivial solution along $\varphi_a^t$
		and returns to it along $\varphi_b^t$,
		following the projection of the arc $\Gamma$
		of the limiting system.}
	\label{fig:reconnection}
\end{figure}

We consider the metrics $g_s \coloneqq e^{2F_s} g_{\mathrm{round}}$ on $S^2$,
where $s = (s_1, s_2, s_3) \in \R^3$
and $F_s \coloneqq s_1 f_1 + s_2 f_2 + s_3 f_3$, with
\begin{align*}
	f_1 &\coloneqq Y_{2,1} + 0.7\, Y_{3,2} + 0.5\, Y_{2,-1}, \\
	f_2 &\coloneqq 0.8\, Y_{2,2} + 0.6\, Y_{3,-1} + 0.4\, Y_{1,1}, \\
	f_3 &\coloneqq 0.9\, Y_{3,1} + 0.5\, Y_{2,-2} + 0.6\, Y_{2,0} + 0.3\, Y_{3,-3},
\end{align*}
and $Y_{\ell, m}$, $|m| \leq \ell$, are the real spherical harmonics of degree $\ell$,
orthonormal in $L^2(S^2, g_{\mathrm{round}})$.
For $s \neq 0$ these metrics have, in general, no isometries.
In dimension two, $\Delta_{g_s} = e^{-2F_s}\Delta_{g_{\mathrm{round}}}$,
so the eigenvalue problem for $-\Delta_{g_s}$
is the generalized problem
\[
	-\Delta_{g_{\mathrm{round}}}\varphi = \lambda\, e^{2F_s}\varphi
	\quad \text{on } S^2.
\]
We discretize it by the Galerkin method
in the space spanned by the spherical harmonics $Y_{\ell, m}$
of degree $\ell \leq 15$,
which has dimension $256$,
and we compute the integrals with a Gauss--Legendre rule
with $56$ nodes in the polar variable
and $112$ equally spaced nodes in the azimuthal variable.
The Allen--Cahn equation on $(S^2, g_s)$ is discretized in the same way.

A double eigenvalue is a phenomenon of codimension two,
so it does not occur along a generic one-parameter family of metrics.
Minimizing the relative gap $(\lambda_5(g_s) - \lambda_4(g_s))/\lambda_4(g_s)$
over the three parameters, we find
\[
	s^* = (-0.023349,\, 0.081407,\, 0.064091),
	\qquad
	\lambda_4(g_{s^*}) = \lambda_5(g_{s^*}) = 5.811196,
\]
with $\lambda_3(g_{s^*}) = 2.079986$ and $\lambda_6(g_{s^*}) = 6.023202$;
the relative gap is below $10^{-13}$,
and the other eigenvalues among the first twelve are simple.
We set $g_0 \coloneqq g_{s^*}$.
As $g_0$ is close to the round metric,
$\lambda_4(g_0), \ldots, \lambda_8(g_0)$ are perturbations
of the eigenvalue $6 = \ell(\ell + 1)$, $\ell = 2$, of the round sphere,
which has multiplicity five
(see Figure~\ref{fig:reconnection}(a)),
and the double eigenvalue is a crossing inside this group.

Along a family $g_t$ as in Proposition~\ref{proposition:family},
the limiting basis $(\varphi_a, \varphi_b)$
depends on the direction from which $g_t$ approaches $g_0$.
With the notation of Remark~\ref{remark:reconnection},
a basis satisfying the hypothesis of Theorem~\ref{theorem:reconnection} exists
if and only if $p_0$ has no critical point on some closed arc of $S(E)$ of length $\pi/2$.
Numerically, $p_0$ has exactly two critical points up to sign,
and the longest open arc without critical points has length $1.7099 > \pi/2$.
This value is stable to six digits
when the truncation $\ell \leq 15$ is replaced by $\ell \leq 10$, $20$ or $25$.
We choose the basis centred in this arc, for which
\begin{gather*}
	\int \varphi_a^4 = 0.169034,
	\quad
	\int \varphi_a^3\varphi_b = -2.39 \times 10^{-5},
	\quad
	\int \varphi_a^2\varphi_b^2 = 0.056235,
	\\
	\int \varphi_a\varphi_b^3 = 3.55 \times 10^{-5},
	\quad
	\int \varphi_b^4 = 0.168210,
\end{gather*}
where the integrals are taken with respect to $\dvol_{g_0}$, and
\[
	-1.86 \times 10^{-4}
	\leq p'(\theta) \leq
	-2.39 \times 10^{-5}
	\qquad
	\text{for all } \theta \in [0, \pi/2];
\]
see Figure~\ref{fig:reconnection}(b).
The function $\varphi \mapsto \int_{S^2}\varphi^4\dvol_{g_{\mathrm{round}}}$
is constant on the unit sphere of $\mathcal{H}_2$ in $L^2(S^2, g_{\mathrm{round}})$,
with value $0.17052$,
as one checks by writing $\varphi(x) = \langle Ax, x\rangle$
with $A$ a traceless symmetric $3 \times 3$ matrix;
accordingly, $\int\varphi_a^4$ and $\int\varphi_b^4$
are close to $3\int\varphi_a^2\varphi_b^2$,
as for a function $p$ that is constant,
and to $0.17052$.
First-order perturbation theory,
as in Lemma~\ref{lemma:splitting}(b)
but within the conformal directions of the family $g_s$,
provides a direction
\[
	\delta s = (0.8800,\, 0.4667,\, -0.0887)
\]
such that,
along $g_t \coloneqq g_{s^* + t\,\delta s}$,
the eigenvalues $\lambda_4(g_t) < \lambda_5(g_t)$ separate linearly in $t$
and the corresponding eigenfunctions converge to $(\varphi_a, \varphi_b)$;
see Figure~\ref{fig:reconnection}(a).
We checked this convergence numerically:
the $L^2$ distance between the eigenbasis of $g_t$ and $(\varphi_a, \varphi_b)$
is $6.5 \times 10^{-3}$ at $t = 10^{-3}$
and $6.5 \times 10^{-5}$ at $t = 10^{-5}$;
this is the convergence required in hypothesis~(b)
of Proposition~\ref{proposition:family}.

\begin{figure}[!ht]
	\centering
	\includegraphics[width=0.62\textwidth]{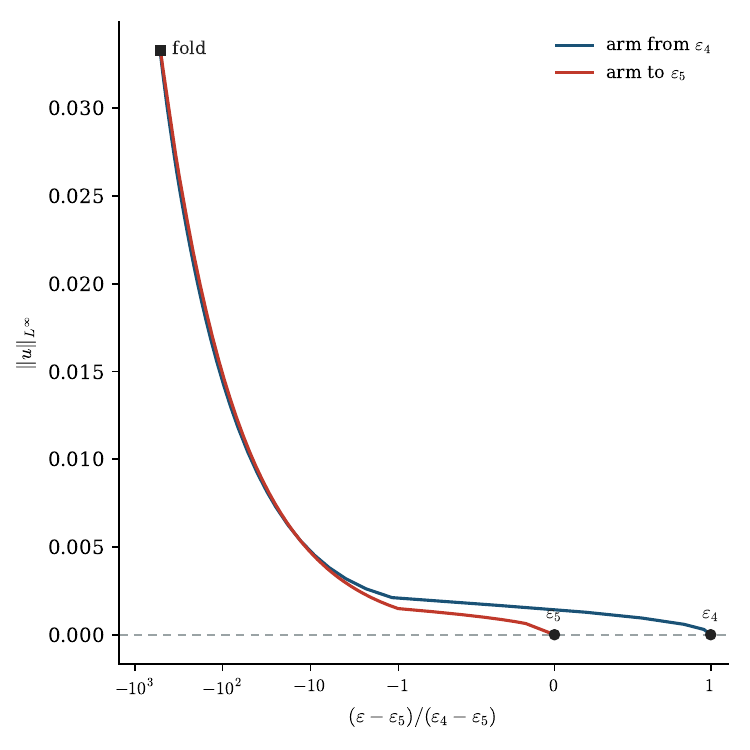}
	\caption{The branch of the discretized Allen--Cahn equation on $(S^2, g_t)$,
		$t = 10^{-5}$, bifurcating from $\eps_4 = \eps_4(g_t)$,
		plotted as $\|u\|_{L^\infty}$ against $(\eps - \eps_5)/(\eps_4 - \eps_5)$,
		with $\eps_5 = \eps_5(g_t)$;
		the horizontal axis is linear between $-1$ and $1$ and logarithmic further left.
		The branch leaves $\eps_4$ (blue arm),
		goes below $\eps_5$, turns back at a fold,
		and returns to the trivial solution at $\eps_5$ (red arm).}
	\label{fig:fold}
\end{figure}

For $t = 10^{-5}$, where $d_t = 1.09 \times 10^{-6}$
with $d_t$ as in Proposition~\ref{proposition:family},
we follow by pseudo-arclength continuation
the branch of solutions of the discretized Allen--Cahn equation on $(S^2, g_t)$
that bifurcates from $(0, \eps_4(g_t))$.
The function $m$ in~\eqref{eq:loop},
computed from the integrals above,
has a unique critical point in $(0, \pi/2)$,
a nondegenerate maximum with value $513.1$,
so Proposition~\ref{proposition:family}(iii) predicts
exactly one fold on each arc of the loop.
In the variables of Lemma~\ref{lemma:rescaling},
the computed branch reaches $m = 514$, where it has a fold,
and then returns to the trivial solution at $m = 1.0000$,
that is, at $(0, \eps_5(g_t))$.
Its maximal norm in $L^2(S^2, g_t)$ is $0.058$.
Along the whole loop,
the computed values of $r = (X^2 + Y^2)^{1/2}$ and $m$,
as functions of $\theta$,
agree with $r(\theta)$ and $m(\theta)$ in~\eqref{eq:loop}
to within $0.2\%$;
see Figure~\ref{fig:reconnection}(c) for the projection on the $(X, Y)$ plane.
The same behaviour is observed for $t = 10^{-4}$.
Figure~\ref{fig:fold} shows the branch
as $\|u\|_{L^\infty}$ against $\eps$:
it leaves $(0, \eps_4(g_t))$,
goes below $\eps_5(g_t)$ down to a fold,
which is the turning point of $\eps$
predicted by Theorem~\ref{theorem:reconnection}(ii)
and Proposition~\ref{proposition:family}(iii),
and returns to $(0, \eps_5(g_t))$.
The two arms of the loop have almost the same amplitude:
along the loop the solution mainly changes its shape,
from $\varphi_4^t$ to $\varphi_5^t$,
as shown in Figure~\ref{fig:reconnection}(c).

The margin in the monotonicity hypothesis is small in absolute terms,
because $g_0$ is close to the round metric
and $p$ varies by only $0.5\%$ over the circle.
For the same reason, the loop is large in the rescaled variables,
and the regime described by Proposition~\ref{proposition:family}
is $d_t \lesssim 10^{-5}$ in this example.
The relevant quantity for the existence of a suitable basis,
namely the length of the longest arc without critical points of $p_0$,
exceeds $\pi/2$ by about $9\%$.
We also sampled other double eigenvalues in the same family:
an arc of length larger than $\pi/2$ without critical points of $p_0$
was observed at all seven sampled points with $\lambda_4 = \lambda_5$,
and at none of the sixteen sampled points
with $\lambda_1 = \lambda_2$ or $\lambda_2 = \lambda_3$.

\appendix

\section{The one-dimensional case}%
\label{sec:one-dimensional}

In this appendix we recall the classical picture in dimension one,
which motivated the questions addressed in this paper.
The only closed one-dimensional manifold, $S^1$,
does not have simple spectrum,
since all nonzero eigenvalues of $-\Delta_{S^1}$ are double.
The natural model is therefore the Neumann problem on an interval $[0, L]$,
\begin{equation}
	\label{eq:AC-1d}
	-\eps^2 u'' + u^3 - u = 0
	\quad \text{in } (0, L),
	\qquad
	u'(0) = u'(L) = 0,
\end{equation}
for which $\lambda_k = k^2\pi^2/L^2$ and $\eps_k = L/(k\pi)$.

\begin{figure}[!htbp]
	\centering
	\includegraphics[width=0.78\textwidth]{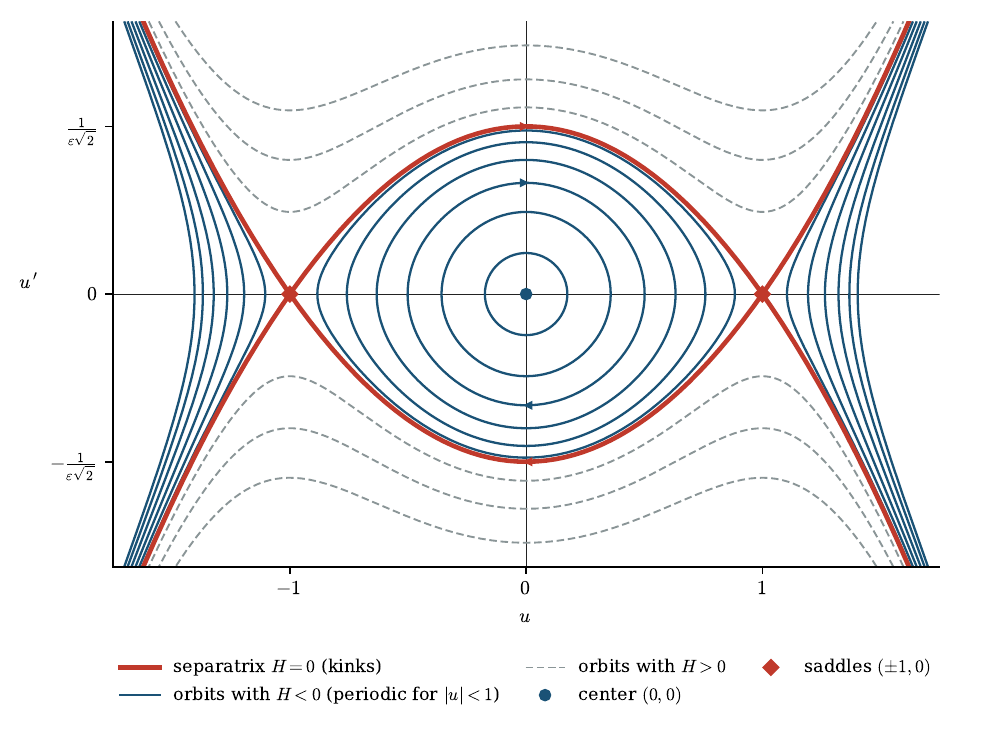}
	\caption{Phase portrait of the equation $-\eps^2u'' + u^3 - u = 0$.
		The origin is a centre surrounded by periodic orbits,
		given by Jacobi elliptic functions,
		and the saddle points $(\pm 1, 0)$ are connected
		by the heteroclinic orbits of the level $H = 0$,
		which are the kink profiles.}
	\label{fig:phase-portrait}
\end{figure}

The equation $-\eps^2 u'' + u^3 - u = 0$ on $\R$ has the first integral
\[
	H(u, u')
	\coloneqq
	\frac{1}{2}(u')^2 - \frac{1}{\eps^2}W(u),
\]
and its phase portrait has a centre at $(0, 0)$
and two saddle points at $(\pm 1, 0)$;
see Figure~\ref{fig:phase-portrait}.
The heteroclinic orbits on the level $H = 0$
are the kink profiles
\[
	u(x) = \pm\tanh\Bigl(\frac{x - x_0}{\eps\sqrt{2}}\Bigr).
\]
The periodic orbits inside the separatrix,
with amplitude $a \in (0, 1)$,
are given by Jacobi elliptic functions:
\[
	u(x)
	=
	a\,\mathrm{sn}\Bigl(\frac{\sqrt{2 - a^2}}{\eps\sqrt{2}}(x - x_0),\, \kappa\Bigr),
	\qquad
	\kappa^2 = \frac{a^2}{2 - a^2},
\]
with period
\begin{equation}
	\label{eq:period}
	T(a, \eps)
	=
	\frac{4\eps\sqrt{2}}{\sqrt{2 - a^2}}\,K(\kappa),
	\qquad
	K(\kappa)
	=
	\int_0^1 \frac{\mathrm{d}t}{\sqrt{(1 - t^2)(1 - \kappa^2t^2)}}.
\end{equation}
As $a \to 0$, these solutions approach the linearized eigenfunctions $a\sin(x/\eps)$;
as $a \to 1$, one has $\kappa \to 1$ and $K(\kappa) \to +\infty$, so that
\begin{equation}
	\label{eq:period-blowup}
	T(a, \eps) \to +\infty
	\quad \text{as } a \to 1,
\end{equation}
and the solutions approach the kinks, which have infinite period.
The Neumann boundary conditions select the orbits
for which $L$ is an integer multiple of the half-period;
the solutions with $k$ zeros in $(0, L)$ satisfy $kT(a, \eps) = 2L$.

The following result is the Neumann analogue
of a classical theorem of Chafee and Infante~\cite{chafee-infante74}.

\begin{proposition}
	\label{proposition:chafee-infante}
	For each $k \geq 1$,
	a pair of branches $\Gamma_k^\pm$ of nonconstant solutions of~\eqref{eq:AC-1d}
	bifurcates from $(0, \eps_k)$.
	The solutions on $\Gamma_k^\pm$ have exactly $k$ zeros in $(0, L)$.
	Each branch is a smooth curve,
	parametrized by the amplitude $a \in (0, 1)$,
	along which $\eps$ decreases monotonically from $\eps_k$ to $0$.
	In particular, no branch returns to the trivial solution,
	and there is no secondary bifurcation.
\end{proposition}

Since $T(a, \eps) = \eps\,T(a, 1)$ by~\eqref{eq:period},
the condition $kT(a, \eps) = 2L$ determines $\eps$ on $\Gamma_k$
as a function of the amplitude:
\begin{equation}
	\label{eq:eps-of-a}
	\eps(a) = \frac{2L}{k\,T(a, 1)},
	\qquad a \in (0, 1).
\end{equation}
The function $T(a, 1)$ is strictly increasing in $a$,
since $K$ is increasing in $\kappa$,
and $\kappa$ and $(2 - a^2)^{-1/2}$ are increasing in $a$;
moreover, $T(a, 1) \to 2\pi$ as $a \to 0$,
and $T(a, 1) \to +\infty$ as $a \to 1$ by~\eqref{eq:period-blowup}.
Hence $\eps(a)$ decreases from $\eps_k$ to $0$ as $a$ increases from $0$ to $1$.

Here the non-reconnection of the branches
can be seen in three independent ways.
We write $\Gamma_k \coloneqq \Gamma_k^+ \cup \Gamma_k^-$.
First, by the uniqueness theorem for ordinary differential equations,
every nonconstant solution has only simple zeros,
and the Neumann condition prevents zeros from reaching the endpoints;
hence the number of zeros is constant
along every connected set of nonconstant solutions.
Moreover, near $(0, \eps_j)$ the nonconstant solutions, normalized,
converge in $C^1$ to $\pm\varphi_j$, which has $j$ simple zeros,
so the branches $\Gamma_k$ and $\Gamma_j$, $j \neq k$, cannot meet.
Second, every solution of~\eqref{eq:AC-1d} is determined by $u(0) = a$,
since $u'(0) = 0$,
and the condition $u'(L) = 0$ is a condition on the period of the orbit,
so each branch is a graph over the amplitude.
Third, by~\eqref{eq:eps-of-a}
the function $a \mapsto \eps(a)$ is strictly monotone,
so the branches have no fold.
In fact, all the nonconstant solutions are nondegenerate,
since a nonzero element of the kernel is proportional to $\partial_a u$,
whose derivative vanishes at $L$ only if $\partial_a T = 0$,
which never happens,
because $\partial_a T(a, \eps) = \eps\,\partial_a T(a, 1)$
is positive for $a \in (0, 1)$ by~\eqref{eq:period};
and Sturm--Liouville theory ties together
the index $k$ of the eigenvalue,
the number $k$ of zeros of the solutions on $\Gamma_k$,
and their Morse index, which is $k$,
in agreement with Theorem~\ref{theorem:local}(d).
In higher dimension none of these arguments is available:
the nodal set of a solution is a hypersurface
whose topology can change along a branch,
there is no shooting argument,
and Theorem~\ref{theorem:reconnection} shows that
reconnection, and hence degeneracy, can occur.

To illustrate the first branch,
we solve~\eqref{eq:AC-1d} numerically on $[0, \pi]$,
for which $\lambda_1 = 1$ and $\eps_1 = 1$.
The solutions on the first branch are odd with respect to the midpoint,
that is, $u(\pi - x) = -u(x)$,
so we solve on $[0, \pi/2]$ with the conditions $u'(0) = 0$ and $u(\pi/2) = 0$,
and we extend the solution by this symmetry.
Imposing the symmetry removes the translation mode of the interface,
whose eigenvalue is exponentially small in $1/\eps$
and makes the problem on the full interval ill-conditioned for small $\eps$.

We use the uniform grid $x_i = ih$, $i = 0, \ldots, N$,
with $h = \pi/(2N)$ and $N = 200$,
the three-point stencil
\[
	u''(x_i) \approx \frac{u_{i-1} - 2u_i + u_{i+1}}{h^2},
	\qquad 1 \leq i \leq N - 1,
\]
the condition $u_N = 0$,
and the ghost-point formula $u''(x_0) \approx 2(u_1 - u_0)/h^2$
at the Neumann endpoint.
Denoting by $D_2$ the resulting matrix
acting on $(u_0, \ldots, u_{N-1})$,
we solve the discrete system
$-\eps^2 D_2 u + u^3 - u = 0$
by Newton's method,
with Jacobian $-\eps^2 D_2 + 3\,\mathrm{diag}(u^2) - I$,
until the Newton step is smaller than $10^{-12}$ in the maximum norm.
We follow the branch by natural continuation in $\eps$,
from $0.95$ down to $0.05$ through $40$ equally spaced values,
using the previous solution as initial guess.
The initial guess at $\eps = 0.95$ is $0.36\cos x$,
close to the amplitude $s \approx 0.365$ predicted by~\eqref{eq:eps-second}
(the proof of Theorem~\ref{theorem:local} applies verbatim
to the Neumann problem):
with $\varphi_1 = \cos x$ one finds $\eps''(0) = -3/4$,
so that $\eps(s) \approx 1 - \frac{3}{8}s^2$.
Natural continuation is adequate here,
since the first branch has no fold,
by Proposition~\ref{proposition:chafee-infante}.

\begin{figure}[!htbp]
	\centering
	\includegraphics[width=\textwidth]{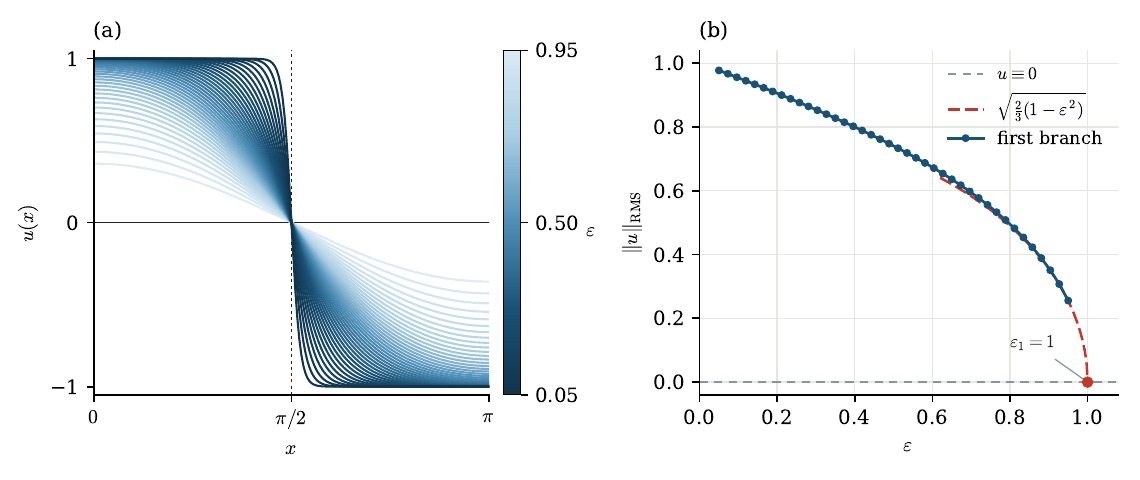}
	\caption{The first branch of~\eqref{eq:AC-1d} on $[0, \pi]$.
		(a)~Solution profiles
		for $40$ equally spaced values of $\eps$
		from $0.95$ (lightest) to $0.05$ (darkest);
		all profiles vanish at $x = \pi/2$.
		(b)~Root mean square norm of the solution versus $\eps$:
		the dashed red curve is the third-order prediction
		near the bifurcation point $\eps_1 = 1$,
		and the dashed grey line is the trivial solution.}
	\label{fig:1d}
\end{figure}

Figure~\ref{fig:1d}(a) shows the computed profiles.
As $\eps$ decreases,
the solution changes from a small multiple of $\cos x$
to a profile close to $1$ on $(0, \pi/2)$ and to $-1$ on $(\pi/2, \pi)$,
with an interface of width $O(\eps)$ at $x = \pi/2$.
Figure~\ref{fig:1d}(b) shows the root mean square norm
\[
	\|u\|_{\mathrm{RMS}}
	\coloneqq
	\Bigl(\frac{1}{\pi}\int_0^\pi u(x)^2\,\mathrm{d}x\Bigr)^{1/2}
\]
along the branch.
It increases monotonically from $0.2555$ at $\eps = 0.95$
to $0.9772$ at $\eps = 0.05$.
Near the bifurcation point it agrees with~\eqref{eq:eps-second},
which gives $\|u\|_{\mathrm{RMS}}^2 = \frac{4}{3}(1 - \eps) + O((1 - \eps)^2)$;
the dashed red curve in Figure~\ref{fig:1d}(b)
is $\sqrt{\frac{2}{3}(1 - \eps^2)}$,
which is the same expansion written in terms of $\eps^2$,
and equals $0.2550$ at $\eps = 0.95$.

\medskip

\section*{Declarations}

\noindent\textbf{Data Availability.}
The numerical algorithms and source code that support the findings of Section~\ref{sec:numerics}
are available from the corresponding author upon reasonable request.

\bigskip
\noindent\textbf{AI disclosure.}
This paper was written with the help of an AI assistant
Claude Fable 5.2 developed by Anthropic,
used mainly to check the consistency of the statements,
the notation, and the arguments.
The problem studied here and the main ideas of the proofs
were provided by the authors.
The numerical example in Section~\ref{sec:numerics}
was found by the AI assistant and checked by the authors.

\bigskip
\noindent\textbf{Acknowledgments.}
J.~H.~Andrade gratefully acknowledges partial support
from the Funda\c{c}\~ao de Amparo \`a Pesquisa do Estado de S\~ao Paulo
(FAPESP, Grant No.~2023/15567-8)
and the Conselho Nacional de Desenvolvimento Cient\'ifico e Tecnol\'ogico
(CNPq, Grants No.~409764/2023-0, 443594/2023-6, 441922/2023-6 and 306014/2025-4).
D.~Corona is a member of the Gruppo Nazionale per l'Analisi Matematica,
la Probabilit\`a e le loro Applicazioni (GNAMPA)
of the Istituto Nazionale di Alta Matematica (INdAM),
and acknowledges partial support from FAPESP
(Thematic Project No.~2022/16097-2).
P.~Piccione gratefully acknowledges partial support
from FAPESP (Thematic Project No.~2022/16097-2),
the National Natural Science Foundation of China
(NSFC, Grant No.~W2541005),
the Guangdong Provincial Key Laboratory
of Mathematical and Neural Dynamical Systems
(Grant No.~2024B1212010004),
and a Distinguished Visiting Professorship
at Great Bay University, China.
S.~Yuan thanks Pak Hang Chris Lau for insightful discussions
and gratefully acknowledges partial support
from the Guangdong Basic and Applied Basic Research Foundation
(Grant No.~2025A1515012560),
the Guangdong Introduction Program
(Grant No.~2023QN10X753)
and the National Foreign Experts Program
(Grant No.~111001819820258003).

\FloatBarrier
\bibliographystyle{amsalpha}
\bibliography{references}

\end{document}